\documentclass[12pt,reqno]{amsart}
\usepackage{amssymb}
\usepackage{braket,caption,dsfont,enumerate,esint,float,mathdots,mathtools}
\usepackage{perpage,pdfpages,pgfplots,thmtools}
\usepackage[margin=2.2cm]{geometry}
\usepackage{tikz,tikz-3dplot}

\usepackage[T1]{fontenc}
\usepackage[english]{babel}
\usepackage{lmodern,microtype,hyperref}

\allowdisplaybreaks
\pgfplotsset{compat=1.17}
\MakePerPage{footnote}

\DeclareMathOperator{\Imr}{Im}
\DeclareMathOperator{\Rer}{Re}

\newcommand{\B}{\mathbb{B}}
\newcommand{\Bc}{\mathcal{B}}
\newcommand{\bs}{\backslash}
\newcommand{\C}{\mathbb{C}}
\newcommand{\Fc}{\mathcal{F}}
\newcommand{\Hb}{\mathbb{H}}
\newcommand{\Id}{\mathrm{I}}
\newcommand{\ol}{\overline}
\newcommand{\R}{\mathbb{R}}
\newcommand{\Rc}{\mathcal{R}}
\newcommand{\Sb}{\mathbb{S}}
\newcommand{\Sc}{\mathcal{S}}
\newcommand{\SL}{\mathrm{SL}}
\newcommand{\tr}{\mathrm{t}}
\newcommand{\ve}{\varepsilon}
\newcommand{\Z}{\mathbb{Z}}

\theoremstyle{plain}
\newtheorem{thm}{Theorem}[section]

\newtheorem{cor}[thm]{Corollary}
\newtheorem{lemma}[thm]{Lemma}
\newtheorem{pblm}[thm]{Problem}
\newtheorem{prop}[thm]{Proposition}

\theoremstyle{definition}
\newtheorem*{defn}{Definition}

\theoremstyle{remark}
\newtheorem*{rmk}{Remark}

\numberwithin{equation}{section}

\title{Uniformly bounded forms and equidistributed forms on the modular surface}

\author{Xiaolong Han}

\address{Department of Mathematics, California State University, Northridge, CA 91330, USA}
\email{xiaolong.han@csun.edu}

\author{Bingrong Huang}

\address{Data Science Institute \& School of Mathematics, Shandong University, Jinan, Shandong 250100, China}
\email{brhuang@sdu.edu.cn}

\makeatletter
\providecommand{\@wraptoccontribs}[2]{}
\makeatother
\contrib[\break with an appendix by]{Peter Humphries}


\thanks{\textit{Note on the first version.}
The constructions and proofs in this paper are our own and were developed without AI assistance. We obtained the main results in February 2026 and shared them privately with a few colleagues; this version is a record of that work. With the help of AI, we have since obtained a full-density version of Theorem 1.1 (see Problem 1.2), which is not included here. We expect to post a revised version containing its proof shortly.}

\begin{document}
\begin{abstract}
We present two constructions of holomorphic cusp forms of weight $k$ on the modular surface. First, we construct orthonormal cusp forms that are uniformly bounded on the entire fundamental domain, including the cusp, as $k\to\infty$. They span a subspace whose dimension is at least $99.2\%$ of the dimension of the space of cusp forms. In contrast, the sup norms of Hecke eigenforms grow with $k$, and every orthonormal basis contains a cusp form whose sup norm is at least of order $k^{\frac14}$. Second, we construct orthonormal cusp forms that are equidistributed with a decay rate of $k^{-\frac12}\sqrt{\log k}$. This is the rate expected for Hecke eigenforms, up to a factor $k^\ve$. These cusp forms have sup norms of order $\sqrt{\log k}$. Both constructions use peak forms derived from the Bergman kernel.
\end{abstract}

\maketitle

\section{Introduction}
Let
\[\Gamma=\SL_2(\Z)=\left\{\begin{pmatrix}
a & b\\
c & d
\end{pmatrix}:a,b,c,d\in\Z,\ ad-bc=1\right\}\]
be the modular group. Each element $\gamma\in\Gamma$ acts on the hyperbolic plane $\Hb=\{z=x+iy:x\in\R,\ y>0\}$ by a linear fractional transformation:
\[\gamma z=\frac{az+b}{cz+d},\quad\text{where }\gamma=\begin{pmatrix}
a & b\\
c & d
\end{pmatrix}\in\Gamma.\]
Write
\[j_\gamma(z)=cz+d.\]
We say that a function $f:\Hb\to\C$ is modular of weight $k$ if
\[f(\gamma z)=j_\gamma(z)^kf(z)\quad\text{for }z\in\Hb\text{ and }\gamma\in\Gamma.\]
A cusp form of weight $k$ is a function that is modular of weight $k$, holomorphic on $\Hb$ and at $\infty$, and vanishes at $\infty$. The space $\Sc_k$ of cusp forms of weight $k$ is non-zero only if $k$ is even, $k\ge12$, and $k\ne14$. For even $k\ge4$, its dimension is
\[N_k:=\dim\Sc_k=\begin{cases}
\left\lfloor\frac{k}{12}\right\rfloor-1, & \text{if }k=2\pmod{12},\\
\left\lfloor\frac{k}{12}\right\rfloor, & \text{if }k\ne2\pmod{12}.
\end{cases}\]
For background on this classical theory, see Iwaniec \cite{I1, I2} and Serre \cite{Se}.

Denote by
\[\Fc=\left\{z\in\Hb:\left|\Rer z\right|\le\frac12\text{ and }|z|\ge1\right\}\]
the standard closed fundamental domain of the modular surface $\Gamma\bs\Hb$. Cusp forms are uniquely determined by their restriction to $\Fc$. Moreover, the space $\Sc_k$ equipped with the Petersson inner product
\[\int_\Fc f(z)\ol{g(z)}y^k\,d\mu(z)\]
is a Hilbert space, where $d\mu(z)=\frac{dxdy}{y^2}$ denotes the hyperbolic measure on $\Hb$. Set
\[F(z)=y^{\frac k2}f(z)\quad\text{and}\quad G(z)=y^{\frac k2}g(z).\]
We then identify the Petersson inner product with the $L^2(\Fc)$ inner product via
\[\int_\Fc f(z)\ol{g(z)}\,y^k\,d\mu(z)=\int_\Fc F(z)\ol{G(z)}\,d\mu(z)=\langle F,G\rangle_{L^2(\Fc)}.\]
Throughout the paper, we use this formulation, and we normalize cusp forms $f\in\Sc_k$ so that $\|y^\frac k2f\|_{L^2(\Fc)}=1$. We call
\[\sup_{z\in\Fc}\left|y^\frac k2f(z)\right|\]
the sup norm of $f$. We study the sup norms and the distribution of mass of cusp forms as $k\to\infty$. To the authors' knowledge, in all previously known examples, the sup norms of cusp forms grow with $k$. For Hecke eigenforms, the sup norms are $k^{\frac14+o(1)}$ by Xia \cite{X}. For random cusp forms, the expected sup norms grow like $\sqrt{\log k}$ on compact sets and like $k^\frac14$, up to a logarithmic factor, on $\Fc$ by Huang--Lester--Wigman--Yesha \cite{HLWY}. Moreover, every orthonormal basis of $\Sc_k$ contains a cusp form whose sup norm is at least of order $k^\frac14$; see Theorem \ref{thm:av}. For the distribution of mass, Hecke eigenforms equidistribute as $k\to\infty$ by Holowinsky--Soundararajan \cite{HS}. The known rate of equidistribution is logarithmic in $k$, while the expected rate is $k^{-\frac12+\ve}$.

In this paper, we construct cusp forms that are uniformly bounded on the entire fundamental domain, and cusp forms that equidistribute at the rate $k^{-\frac12}\sqrt{\log k}$. Both constructions use peak forms derived from the Bergman kernel, and neither uses Hecke operators.

Our first main result establishes the existence of cusp forms that are uniformly bounded on $\Fc$.

\begin{thm}[Uniformly bounded cusp forms]\label{thm:Bdd}
Let $k\ge12$ be an even integer with $k\ne14$. Then there is an orthonormal set $\{u_n\}_{n=1}^{\tilde N_k}$ in $\Sc_k$ such that
\begin{enumerate}[(i)]
\item
\[\frac{\tilde N_k}{N_k}\ge99.2\%;\]
\item for $n=1,\dots,\tilde N_k$,
\[\sup_{z\in\Fc}\left|y^\frac k2u_n(z)\right|\ll1.\]
\end{enumerate}
Here, the implied constant is absolute; in particular, it is independent of $k$ and $n$.
\end{thm}

\begin{rmk}
By Xia \cite{X}, the sup norms of Hecke eigenforms are at least of order $k^{\frac14-\ve}$. Theorem \ref{thm:Bdd} shows that this growth is not necessary on most of $\Sc_k$: the cusp forms $\{u_n\}_{n=1}^{\tilde N_k}$ form a uniformly bounded orthonormal basis of a subspace of $\Sc_k$ of dimension at least $0.992N_k$. Moreover, these cusp forms decay exponentially in $k$ above a fixed height; see \eqref{eq:uatcusp}.
\end{rmk}

\begin{rmk}
Theorem \ref{thm:av} shows that no orthonormal basis of $\Sc_k$ consists of cusp forms whose sup norms are bounded uniformly in $k$. More precisely, every orthonormal basis of $\Sc_k$ contains a cusp form whose sup norm is at least of order $k^\frac14$. We therefore ask whether the density $99.2\%$ in Theorem \ref{thm:Bdd} can be improved to density one.
\end{rmk}

\begin{pblm}\label{prob:Bdd}
Determine whether there are orthonormal sets $\{u_n\}_{n=1}^{\tilde N_k}$ in $\Sc_k$ such that $\tilde N_k/N_k\to1$ as $k\to\infty$ and
\[\sup_{1\le n\le\tilde N_k}\sup_{z\in\Fc}\left|y^\frac k2u_n(z)\right|\ll1.\]
\end{pblm}

Our second main result concerns the existence of cusp forms that equidistribute at the rate $k^{-\frac12}\sqrt{\log k}$.

\begin{thm}[Equidistributed cusp forms]\label{thm:equid}
Let $k\ge12$ be an even integer with $k\ne14$. Then there is an orthonormal set $\{u_m\}_{m=1}^{M_k}$ in $\Sc_k$ such that
\begin{enumerate}[(i)]
\item
\[M_k\asymp\frac{k}{\log k};\]
\item for each $h\in C^\infty_0(\Fc)$ and $m=1,\dots,M_k$,
\begin{equation}\label{eq:equid}
\left|\int_\Fc h(z)\left|u_m(z)\right|^2y^k\,d\mu(z)-\frac3\pi\int_\Fc h(z)\,d\mu(z)\right|\ll\|h\|_{C^1(\Fc)}\cdot k^{-\frac12}\sqrt{\log k};
\end{equation}
\item for $m=1,\dots,M_k$,
\[\sup_{z\in\Fc}\left|y^\frac k2u_m(z)\right|\asymp\sqrt{\log k}.\]
\end{enumerate}
Here, $C_0^\infty(\Fc)$ is the space of smooth functions with compact support in the interior of $\Fc$, and
\[\|h\|_{C^1(\Fc)}=\|h\|_{L^\infty(\Fc)}+\|y\nabla h\|_{L^\infty(\Fc)},\]
where $\nabla$ is the Euclidean gradient.
\end{thm}

\begin{rmk}
The rate $k^{-\frac12}\sqrt{\log k}$ in (ii) is the rate expected for Hecke eigenforms, up to the factor $k^\ve$. For Hecke eigenforms, this rate follows from the Grand Riemann Hypothesis for the associated $L$-functions; see, for example, Luo--Sarnak \cite[Equation 1.2]{LS}. To the authors' knowledge, no cusp forms were previously shown to equidistribute at such a rate. The cusp forms constructed in Theorem \ref{thm:equid} have sup norms comparable to $\sqrt{\log k}$, and hence are not uniformly bounded as $k\to\infty$. We do not know whether there exists a sequence of cusp forms satisfying both mass equidistribution and a uniform sup norm bound.
\end{rmk}

\subsection{Distribution of zeros}
It is well known that a non-zero cusp form $u\in\Sc_k$ has $\frac{k}{12}$ zeros on the compactified modular surface, counted with multiplicity and with weights at the elliptic points, including zeros at the cusp; see Serre \cite[Section VII.3]{Se}. A consequence of mass equidistribution as in \eqref{eq:equid} is that the zeros of such cusp forms become equidistributed on the modular surface as $k\to\infty$. More precisely, let $\Omega\subset\Fc$ be a compact set with $\mu(\partial\Omega)=0$. Suppose that $u=u_k\in\Sc_k$ is a sequence of cusp forms that satisfies \eqref{eq:equid}. Then
\begin{equation}\label{eq:zero}
\lim_{k\to\infty}\frac{\#\left\{w\in\Omega:u(w)=0\right\}}{\frac{k}{12}}=\frac{\mu(\Omega)}{\mu(\Fc)}=\frac3\pi\mu(\Omega).
\end{equation}
Here and below, zeros are counted with multiplicity and with the usual weights at the elliptic points, with boundary identifications understood. This implication was proved by Rudnick \cite{R}. Combined with Holowinsky--Soundararajan \cite{HS}, it applies to Hecke eigenforms. See also Nonnenmacher--Voros \cite{NV} and Shiffman--Zelditch \cite{SZ} for related results on the distribution of zeros of holomorphic sections on compact K\"ahler manifolds.

More recently, Lester--Matom\"aki--Radziwi{\l\l} \cite{LMR} proved ``small scale equidistribution'' of zeros of certain cusp forms. That is, \eqref{eq:zero} holds for $\Omega=B(z,r)$, where
\[B(z,r)=\left\{w\in\Fc:d_\Gamma(w,z)<r\right\}\]
is a geodesic ball whose radius $r\to0$ as $k\to\infty$. Here, $d_\Gamma$ is the hyperbolic distance on the modular surface $\Gamma\bs\Hb$; see \eqref{eq:dGamma}. In particular, \cite[Theorem 2.1]{LMR} gives small scale equidistribution of zeros from a quantitative local non-vanishing condition. Our construction satisfies this condition at the scale $k^{-\frac12+\ve}$, since every point in a fixed compact subset of the interior of $\Fc$ lies within distance $O(k^{-\frac12}\sqrt{\log k})$ of a selected point, and the constructed forms have size $\gg\sqrt{\log k}$ at every selected point; see \eqref{eq:Uzj}. Although \cite{LMR} considers Hecke eigenforms, the proof of \cite[Theorem 2.1]{LMR} uses only Rudnick's formula for the zeros and Rudnick's bound $|y^{\frac k2}f|\ll k^{\frac12}$ on compact sets, both of which hold for every $L^2$-normalized cusp form $f$. Moreover, the distribution of the selected points and the localization of the peak forms give small scale equidistribution of mass. This leads to the following result.

\begin{cor}[Small scale equidistribution]\label{cor:small}
Let $u$ be a cusp form as in Theorem \ref{thm:equid}. For each fixed $\ve>0$ and all sufficiently large $k$, the following holds.
\begin{enumerate}[(i)]
\item \textit{Small scale equidistribution of mass.} For $z\in\Fc$ with $\Imr z\le k^{\frac12-\ve}$ and $k^{-\frac12+\ve}\le r\le1$,
\[\int_{B(z,r)}|u(w)|^2(\Imr w)^k\,d\mu(w)=\frac3\pi\mu\left(B(z,r)\right)+O_\ve\left(rk^{-\frac12+\frac\ve2}\right).\]
\item \textit{Small scale equidistribution of zeros.} Let $Y_0\ge1$ be fixed. For $z\in\Fc$ with $\Imr z\le Y_0$ and $k^{-\frac14+\ve}\le r\le1$, provided that $B(z,2r)$ is contained in the interior of $\Fc$,
\[\frac{\#\left\{w\in B(z,r):u(w)=0\right\}}{\frac{k}{12}}=\frac3\pi\mu\left(B(z,r)\right)+O_{Y_0,\ve}\left(rk^{-\frac14+\frac\ve2}\right).\]
\end{enumerate}
\end{cor}

\subsection{Ideas of the proofs}
Both constructions are based on peak forms. For $z\in\Fc$ away from the elliptic points, the peak form centered at $z$ is given by the normalized Bergman kernel
\[\Phi_z^k(w)=\frac{\Pi_k(w,z)}{\sqrt{\Pi_k(z,z)}};\]
see Section \ref{sec:peak}. It has unit $L^2$ norm, satisfies $|\Phi_z^k(z)|\asymp k^\frac12$, and decays rapidly at hyperbolic distance much larger than $k^{-\frac12}$ from $z$.

Following the strategy of Shiffman \cite{Sh}, we proceed in three steps. First, we select points in $\Fc$ with hyperbolic spacing $Ak^{-\frac12}$, so that the associated peak forms are almost orthogonal. Second, we orthonormalize the peak forms by the inverse square root of their Gram matrix. Third, we take the discrete Fourier transform of the resulting orthonormal set. Each of the resulting cusp forms is spread over all selected points. Since there are $\asymp A^{-2}k$ selected points, its sup norm is of order $A$.

The spacing parameter $A$ balances two effects. A larger $A$ makes the peak forms closer to orthogonal, but leaves fewer points and increases the sup norms.

For Theorem \ref{thm:Bdd}, we take $A$ to be an absolute constant, so that the sup norms are bounded. The almost orthogonality is controlled by a theta series, and it holds as long as $A^2>12.6652$. This gives the density $99.2\%$. The selected points lie below a fixed height, and the constructed cusp forms decay exponentially in $k$ high in the cusp.

For Theorem \ref{thm:equid}, we take $A=a\sqrt{\log k}$ with a large absolute constant $a$. Then the peak forms are orthogonal up to a negative power of $k$, and the orthonormalization changes them only slightly. So the mass of each constructed cusp form is approximately the average of the masses of the peak forms. We choose the points as the centers of rectangles of equal hyperbolic area, which cover $\Fc$ up to a set of measure $O(k^{-\frac12}\sqrt{\log k})$. This gives equidistribution at the rate $Ak^{-\frac12}\asymp k^{-\frac12}\sqrt{\log k}$, and sup norms of order $A\asymp\sqrt{\log k}$.

\subsection{Background on the sup norms of cusp forms}
For surveys, we refer to Sarnak \cite{Sa2} on the sup norm problem and \cite{Sa3} on mass distribution. We now compare Theorems \ref{thm:Bdd} and \ref{thm:equid} with the literature in more detail.

Rudnick \cite[Proposition 3]{R} proved that for each compact set $\Omega\subset\Fc$,
\[\sup_{z\in\Omega}\left|y^\frac k2f(z)\right|\ll_\Omega k^\frac12\quad\text{for }f\in\Sc_k.\]
On the full fundamental domain, Steiner \cite{St} established the global bound
\[\sup_{z\in\Fc}\left|y^\frac k2f(z)\right|\ll k^\frac34.\]
Both bounds are sharp. Using arguments of Sarnak \cite{Sa2}, one can construct cusp forms attaining size $k^\frac12$ on compact sets and $k^\frac34$ near the cusp, as made explicit by Huang--Lester--Wigman--Yesha \cite{HLWY}.

On the modular surface, there is a commuting family of self-adjoint Hecke operators. So one can choose an orthonormal basis of $\Sc_k$ consisting of simultaneous eigenforms of all Hecke operators. These Hecke eigenforms are expected to have smaller sup norms than general cusp forms. Indeed, Xia \cite{X} proved that for Hecke eigenforms $f\in\Sc_k$,
\[k^{\frac14-\ve}\ll_\ve\sup_{z\in\Fc}\left|y^\frac k2f(z)\right|\ll_\ve k^{\frac14+\ve}.\]
More recently, Huang--Lester--Wigman--Yesha \cite{HLWY} studied the sup norms of random cusp forms. Let $\{f_j\}_{j=1}^{N_k}$ be an orthonormal basis of $\Sc_k$. Set
\[f=\sum_{1\le j\le N_k}p_jf_j,\]
where the vector $(p_1,\dots,p_{N_k})$ is drawn uniformly from the unit sphere in $\C^{N_k}$. Let $\Omega\subset\Fc$ be a fixed compact set of positive area. Then the expected value of $\sup_{z\in\Omega}|y^\frac k2f(z)|$ is $\asymp\sqrt{\log k}$, and this supremum concentrates exponentially around its median. On the full domain, the expected supremum is attained near the cusp and grows like $k^\frac14$, up to a logarithmic factor. The factor $\sqrt{\log k}$ on compact sets parallels the behavior of random eigenfunctions and random holomorphic sections on compact manifolds; see Burq--Lebeau \cite{BL} and Shiffman--Zelditch \cite{SZ}. The larger values near the cusp reflect the non-compactness of the modular surface.

Our construction follows the strategy of Shiffman \cite{Sh}, who constructed uniformly bounded orthonormal holomorphic sections of powers of a positive line bundle on a compact K\"ahler manifold, with density at least $0.99564$ in complex dimension one. Using reproducing kernels at Fekete points, Marzo--Ortega-Cerd\`a \cite{MOC} obtained density $1-\ve$ for each $\ve>0$. Theorem \ref{thm:Bdd} is an analogue of these results on the non-compact modular surface. However, the methods in \cite{Sh, MOC} and in this paper do not produce an orthonormal basis of uniformly bounded forms; see the remarks after Theorem \ref{thm:Bdd}.

Bourgain \cite{B1, B2} constructed uniformly bounded
orthonormal bases of the spaces of homogeneous holomorphic
polynomials on the unit balls in $\C^2$ and $\C^3$.
These constructions use the geometry of the sphere and differ from the techniques in this paper and in \cite{Sh, MOC}. Han \cite{Ha2} studied the distribution of such bases in $\C^2$.

\subsection{Background on the distribution of cusp forms}
Since $\dim\Sc_k\asymp k$, there is a large collection of cusp forms in $\Sc_k$. They display a wide variety of distributional behaviors, which is the subject of extensive study; see Sarnak \cite{Sa3} for an overview. For example, let $\Delta\in\Sc_{12}$ be the Ramanujan delta function. For $12\mid k$, the $L^2$-normalized cusp form $\Delta^{\frac{k}{12}}$ concentrates at the elliptic point $e^{\frac{\pi i}{3}}$ as $k\to\infty$. Moreover, the peak forms, which play a central role in the proofs of Theorems \ref{thm:Bdd} and \ref{thm:equid}, concentrate near their centers; see Proposition \ref{prop:Phi} for a precise description.

A central question in the study of cusp forms is to characterize those whose mass equidistributes. The Quantum Unique Ergodicity (QUE) conjecture of Rudnick--Sarnak \cite{RS} concerns Laplace eigenfunctions; its holomorphic analogue asserts that Hecke eigenforms are equidistributed as $k\to\infty$. An averaged version of this conjecture was proved by Luo \cite{L} and Luo--Sarnak \cite{LS}; see also earlier work of Sarnak \cite{Sa1}, which proved QUE for dihedral forms on congruence subgroups.

The QUE conjecture for Hecke eigenforms on the modular surface was proved by Holowinsky \cite{Ho}, Soundararajan \cite{So}, and Holowinsky--Soundararajan \cite{HS}. Their argument gives equidistribution with a logarithmic rate in $k$. That is, \eqref{eq:equid} holds with the right-hand side replaced by $O_h((\log k)^{-c})$ for some absolute constant $c>0$. Subsequent improvements of the rate appear in work of Lester--Matom\"aki--Radziwi{\l\l} \cite{LMR} and Huang \cite{Hu}, although the rate in these works remains logarithmic. The proofs of these results \cite{Ho, Hu, HS, LS, LMR, Sa1, So} rely on number-theoretic input, most notably estimates of $L$-functions associated with Hecke eigenforms; see Iwaniec--Sarnak \cite{IS} for an account of these connections.

\subsection{Notation}
In this paper, $f=O(g)$ and $f\ll g$ mean that $|f|\le Cg$ for some absolute constant $C>0$. The notations $f=O_a(g)$ and $f\ll_a g$ mean that $|f|\le Cg$ for some constant $C=C(a)>0$. Moreover, if $f\ll g$ and $g\ll f$, then we write $f\asymp g$. If $f\ll_a g$ and $g\ll_a f$, then we write $f\asymp_a g$. Throughout the paper, implied constants are absolute unless indicated by subscripts.

\subsection*{Organization of the paper}
In Section \ref{sec:Bergman}, we recall estimates of the Bergman kernel and define peak forms; in Section \ref{sec:Bdd}, we prove Theorem \ref{thm:Bdd}; in Section \ref{sec:equid}, we prove Theorem \ref{thm:equid}; in Appendix \ref{sec:Av}, Peter Humphries proves Theorem \ref{thm:av}, which shows that no orthonormal basis of $\Sc_k$ is uniformly bounded.

\section{From the Bergman kernel to peak forms}\label{sec:Bergman}
In this section, we recall estimates of the Bergman kernel from Huang--Lester--Wigman--Yesha \cite{HLWY}, derive an off-diagonal estimate, and define peak forms.

\subsection{Hyperbolic geometry}
Denote by $|z-w|$ the Euclidean distance between $z=x+iy$ and $w=s+it$ in $\Hb$:
\[|z-w|=\sqrt{(x-s)^2+(y-t)^2}.\]
The hyperbolic distance $d_\Hb(z,w)$ on $\Hb$ satisfies
\begin{equation}\label{eq:u}
\cosh d_\Hb(z,w)=1+2u(z,w),\quad\text{where }u(z,w)=\frac{|z-w|^2}{4yt}.
\end{equation}
Equivalently,
\[\sinh\frac{d_\Hb(z,w)}{2}=\frac{|z-w|}{2\sqrt{yt}}.\]
We also define the hyperbolic distance on the modular surface by
\begin{equation}\label{eq:dGamma}
d_\Gamma(z,w)=\min_{\gamma\in\Gamma}d_\Hb(\gamma z,w).
\end{equation}
We identify each $h\in C_0^\infty(\Fc)$ with its $\Gamma$-invariant extension to $\Hb$, which is smooth since the support of $h$ is a compact subset of the interior of $\Fc$. The length $y|\nabla h|$ of the gradient of $h$ in the hyperbolic metric is also $\Gamma$-invariant. Hence,
\begin{equation}\label{eq:Lip}
|h(z)-h(w)|\le\|y\nabla h\|_{L^\infty(\Fc)}\cdot d_\Gamma(z,w)\quad\text{for }z,w\in\Hb.
\end{equation}
Moreover, for $z,w\in\Hb$ and $n\in\R$,
\begin{equation}\label{eq:log}
\left|\log\frac{|z-n|}{|w-n|}\right|\le d_\Hb(z,w).
\end{equation}
Indeed, $\Imr\zeta\le|\zeta-n|$ for $\zeta\in\Hb$, so the hyperbolic length of each path from $z$ to $w$ is at least $|\log|z-n|-\log|w-n||$. The next lemma bounds $d_\Gamma$ from below near points away from the boundary of $\Fc$ or from the unit circle.

\begin{lemma}\label{lemma:sep}
Let $\delta>0$. Suppose that $z,w\in\Fc$.
\begin{enumerate}[(i)]
\item If $d_\Hb(w,\partial\Fc)\ge\delta$, then
\[d_\Gamma(z,w)\ge\min\left\{\delta,d_\Hb(z,w)\right\}.\]
\item If $|w|\ge e^\delta$, then
\[d_\Gamma(z,w)\ge\min\left\{\delta,\min_{n\in\Z}d_\Hb(z+n,w)\right\}.\]
\end{enumerate}
\end{lemma}

\begin{proof}
Notice that the translates $\gamma\Fc$, $\gamma\in\Gamma$, cover $\Hb$, that two distinct translates have disjoint interiors, and that $\gamma\Fc=\Fc$ only if $\gamma=\pm\Id$. Moreover, if $z,z'\in\Fc$ and $z'=\gamma z$, where $\gamma$ is not of the form
\[\pm\begin{pmatrix}
1 & n\\
0 & 1
\end{pmatrix}\quad\text{for some }n\in\Z,\]
then $|z|=|z'|=1$. See Serre \cite[Section VII.1]{Se}. Let $\gamma\in\Gamma$.

(i) If $\gamma=\pm\Id$, then $d_\Hb(\gamma z,w)=d_\Hb(z,w)$. Otherwise, $\gamma z\in\gamma\Fc$ is not in the interior of $\Fc$, so
\[d_\Hb(\gamma z,w)\ge d_\Hb(w,\partial\Fc)\ge\delta.\]
This proves (i).

(ii) If $\gamma$ is of the form above, then $\gamma z=z+n$. Otherwise, let $n$ be an integer nearest to $\Rer\gamma z$. If $|\gamma z-n|\ge1$, then $\gamma z-n\in\Fc$, and the second fact above gives $|\gamma z-n|=1$. So $|\gamma z-n|\le1$ in all cases. Since $|\Rer w|\le\frac12$, we have $|w-n|\ge|w|\ge e^\delta$. Hence, by \eqref{eq:log},
\[d_\Hb(\gamma z,w)\ge\log\frac{|w-n|}{|\gamma z-n|}\ge\delta.\]
This proves (ii).
\end{proof}

\subsection{Bergman kernel}
\begin{defn}[Bergman kernel]
Let $k\ge4$ be an even integer. Suppose that $\{f_j\}_{j=1}^{N_k}$ is an orthonormal basis of $\Sc_k$. Write $F_j(z)=y^\frac k2 f_j(z)$ for $j=1,\dots,N_k$. We define the Bergman kernel by
\[\Pi_k(z,w)=\sum_{1\le j\le N_k}F_j(z)\ol{F_j(w)}\quad\text{for }z,w\in\Hb.\]
\end{defn}

The Bergman kernel $\Pi_k$ does not depend on the choice of orthonormal basis. For $z=x+iy$, $w=s+it\in\Hb$ and $\gamma\in\Gamma$, set
\[\ell_\gamma(z,w)=\frac{2i\sqrt{yt}}{j_\gamma(z)(\gamma z-\ol w)}.\]
Then
\begin{equation}\label{eq:Bergman}
\Pi_k(z,w)=\frac{k-1}{4\pi}\cdot\frac{R_k(z,w)}{2},\quad\text{where }R_k(z,w)=\sum_{\gamma\in\Gamma}\ell_\gamma(z,w)^k.
\end{equation}
See Huang--Lester--Wigman--Yesha \cite[Equation 3.7]{HLWY} for this identity and related references.

Denote by
\[e_1=e^\frac{\pi i}{3},\quad e_2=i,\quad e_3=e^\frac{2\pi i}{3}\]
the elliptic fixed points of $\Gamma$ in $\Fc$; here, $e_1$ and $e_3$ represent the same point of the modular surface. Let $0<\delta<1$. Define
\[\Omega_\delta=\left\{z\in\Fc:\left|z-e_1\right|\le\delta\right\}\cup\left\{z\in\Fc:\left|z-e_2\right|\le\delta\right\}\cup\left\{z\in\Fc:\left|z-e_3\right|\le\delta\right\}.\]
Define
\[\Fc_\delta=\Fc\setminus\Omega_\delta=\left\{z\in\Fc:\left|z-e_1\right|>\delta,\ \left|z-e_2\right|>\delta,\ \left|z-e_3\right|>\delta\right\}.\]
Huang--Lester--Wigman--Yesha \cite[Section 3]{HLWY} derived an estimate for $R_k(z,w)$ when $z\in\Fc_\delta$ and $|z-w|\le c_0\delta$, where $0<c_0<\frac12$ is an absolute constant. In this regime,
\begin{equation}\label{eq:off}
R_k(z,w)=2\left(\frac{2i\sqrt{yt}}{z-\ol w}\right)^k+O\left(e^{-c_0k\delta^2}+ye^{-\frac{k}{17y^2}}\right).
\end{equation}
Taking $w=z$ in \eqref{eq:off}, we obtain the following on-diagonal estimate.

\begin{prop}[On-diagonal estimates of the Bergman kernel]\label{prop:on}
Let $c_0$ be as in \eqref{eq:off}. Then uniformly for all even integers $k\ge4$, $0<\delta<1$, and $z=x+iy\in\Fc_\delta$,
\[\Pi_k(z,z)=\frac{k-1}{4\pi}+k\cdot O\left(e^{-c_0k\delta^2}+ye^{-\frac{k}{17y^2}}\right).\]
\end{prop}

We also need an off-diagonal estimate for $\Pi_k(z,w)$ with $z,w\in\Fc$. Writing $\gamma z=x'+iy'$, we have
\[|\ell_\gamma(z,w)|^2=\frac{4y't}{\left|\gamma z-\ol w\right|^2}=\frac{4y't}{(x'-s)^2+(y'+t)^2}=\frac{4y't}{|\gamma z-w|^2+4y't}.\]
By \eqref{eq:u}, this gives
\begin{align*}
|\ell_\gamma(z,w)|&=\left(1+\frac{|\gamma z-w|^2}{4y't}\right)^{-\frac12}\\
&=(1+u(w,\gamma z))^{-\frac12}\\
&=\left(\frac{\cosh d_\Hb(w,\gamma z)+1}{2}\right)^{-\frac12}\\
&=\left(\cosh\frac{d_\Hb(w,\gamma z)}{2}\right)^{-1}.
\end{align*}
Iwaniec \cite[Lemma 2.11]{I2} shows that for each $X\ge1$,
\[\#\{\gamma\in\Gamma:u(w,\gamma z)\le X\}\ll tX.\]
Hence, as in \cite[Equation 3.14]{HLWY},
\[\sum_{\gamma\in\Gamma}(1+u(w,\gamma z))^{-2}\ll t.\]
Consequently,
\begin{align*}
|R_k(z,w)|&\le\sum_{\gamma\in\Gamma}|\ell_\gamma(z,w)^k|\\
&=\sum_{\gamma\in\Gamma}(1+u(w,\gamma z))^{-\frac k2}\\
&\le\max_{\gamma\in\Gamma}(1+u(w,\gamma z))^{-\frac k2+2}\sum_{\gamma\in\Gamma}(1+u(w,\gamma z))^{-2}\\
&\ll\max_{\gamma\in\Gamma}\left(\cosh\frac{d_\Hb(w,\gamma z)}{2}\right)^{-k+4}\cdot t\\
&=t\left(\cosh\frac{d_\Gamma(w,z)}{2}\right)^{-k+4}.
\end{align*}
Since $\Pi_k(z,w)=\ol{\Pi_k(w,z)}$, we obtain the following result.

\begin{prop}[Off-diagonal estimates of the Bergman kernel]\label{prop:off}
There is an absolute constant $C_0>0$ such that uniformly for all even integers $k\ge4$ and $z=x+iy$, $w=s+it\in\Fc$,
\[|\Pi_k(z,w)|\le C_0\min\{y,t\}\cdot k\left(\cosh\frac{d_\Gamma(w,z)}{2}\right)^{-k+4}.\]
In particular, if $0<d_0\le1$ and $d_\Gamma(w,z)\ge d_0$, then
\[|\Pi_k(z,w)|\le C_0\min\{y,t\}\cdot k e^{-\frac{kd_0^2}{9}}.\]
\end{prop}

The second estimate follows from the first, after enlarging $C_0$ if necessary. Indeed, if $0\le s\le\frac12$, then
\[\log\cosh s\ge\frac{s^2}{2}-\frac{s^4}{12}\ge\frac{4s^2}{9}.\]
So if $0<d_0\le1$ and $d_\Gamma(w,z)\ge d_0$, then
\[\left(\cosh\frac{d_\Gamma(w,z)}{2}\right)^{-k+4}\le\left(\cosh\frac{d_0}{2}\right)^{-k+4}\le\left(\cosh\frac12\right)^4e^{-\frac{kd_0^2}{9}}\le2e^{-\frac{kd_0^2}{9}}.\]
This proves the second estimate.

\subsection{Peak forms}\label{sec:peak}
\begin{defn}
Let $k\ge12$ be an even integer with $k\ne14$. Suppose that $0<\delta<1$ and $z\in\Fc_\delta$. Define
\[\Phi^k_z(w)=\frac{\Pi_k(w,z)}{\sqrt{\Pi_k(z,z)}}\quad\text{for }w\in\Fc.\]
\end{defn}

Write $\phi_z^k(w)=t^{-\frac k2}\Phi_z^k(w)$, where $w=s+it\in\Fc$. Then $\phi^k_z\in\Sc_k$. By Proposition \ref{prop:on},
\begin{equation}\label{eq:Phiatcenter}
|\Phi^k_z(z)|^2=\Pi_k(z,z)=\frac{k-1}{4\pi}+k\cdot O\left(e^{-c_0k\delta^2}+ye^{-\frac{k}{17y^2}}\right).
\end{equation}
By Proposition \ref{prop:off}, if $z$ and $w$ are fixed with $d_\Gamma(z,w)>0$, then
\[\Phi^k_z(w)\to0\quad\text{as }k\to\infty.\]
Moreover, for $z_1=x_1+iy_1$, $z_2=x_2+iy_2\in\Fc_\delta$,
\begin{align*}
\left\langle\Phi^k_{z_1},\Phi^k_{z_2}\right\rangle_{L^2(\Fc)}&=\frac{\left\langle\Pi_k\left(\cdot,z_1\right),\Pi_k\left(\cdot,z_2\right)\right\rangle_{L^2(\Fc)}}{\sqrt{\Pi_k\left(z_1,z_1\right)\Pi_k\left(z_2,z_2\right)}}\\
&=\frac{1}{\sqrt{\Pi_k\left(z_1,z_1\right)\Pi_k\left(z_2,z_2\right)}}\sum_{1\le j,l\le N_k}\ol{F_j\left(z_1\right)}F_l\left(z_2\right)\left\langle F_j,F_l\right\rangle_{L^2(\Fc)}\\
&=\frac{\Pi_k\left(z_2,z_1\right)}{\sqrt{\Pi_k\left(z_1,z_1\right)\Pi_k\left(z_2,z_2\right)}}.
\end{align*}
In particular,
\[\left\|\Phi_z^k\right\|_{L^2(\Fc)}=1.\]
For each fixed $z\in\Fc_\delta$, the function $\Phi_z^k$ has unit $L^2$ norm, satisfies $|\Phi_z^k(z)|\asymp k^{\frac12}$, and decays away from $z$ as $k\to\infty$. Then $\phi_z^k$ is an $L^2$-normalized form with respect to the Petersson inner product in $\Sc_k$, which is concentrated at $z$. We call $\phi_z^k$ the peak form of weight $k$ centered at $z$.

\section{Proof of Theorem \ref{thm:Bdd}}\label{sec:Bdd}
In this section, we prove Theorem \ref{thm:Bdd}. To construct uniformly bounded cusp forms in $\Sc_k$, we proceed in three steps, following the strategy developed by Shiffman \cite{Sh}:
\begin{enumerate}[(1)]
\item Select a collection of well-separated points $\{z_n\}_{n=1}^{\tilde N_k}$ in $\Fc$ so that the associated $\{\Phi_n\}_{n=1}^{\tilde N_k}$ are almost orthogonal in $L^2(\Fc)$.
\item Modify $\{\Phi_n\}_{n=1}^{\tilde N_k}$ to obtain an orthonormal set $\{\Psi_n\}_{n=1}^{\tilde N_k}$.
\item For each $n=1,\dots,\tilde N_k$, define the linear combinations
\[U_n=\frac{1}{\sqrt{\tilde N_k}}\sum_{1\le l\le \tilde N_k}e^{\frac{2\pi inl}{\tilde N_k}}\Psi_l.\]
Then $\{U_n\}_{n=1}^{\tilde N_k}$ is an orthonormal set in $L^2(\Fc)$, and each $U_n$ is uniformly bounded. Theorem \ref{thm:Bdd} then follows with $u_n(z)=y^{-\frac k2}U_n(z)$ for $n=1,\dots,\tilde N_k$.
\end{enumerate}
Throughout the section, we assume that $k$ is sufficiently large. For the remaining finitely many even integers $k\ge12$ with $k\ne14$, Theorem \ref{thm:Bdd} holds with an orthonormal basis $\{u_n\}_{n=1}^{N_k}$ of $\Sc_k$, after enlarging the implied constant in (ii).

\subsection{Point selection}\label{sec:pt}
Let $0<\delta<\frac14$ and $A,B\ge1$ be absolute constants, to be chosen in Section \ref{sec:almost}. We select points in $\Fc$ whose associated peak forms are used in the construction.

We first choose the $y$-coordinates inductively. Set
\[L=\lfloor Bk^\frac12\rfloor\quad\text{and}\quad y_0=\frac{\sqrt3}{2}.\]
Define
\[y_l=y_{l-1}+Ay_{l-1}k^{-\frac12}=\frac{\sqrt3}{2}\left(1+Ak^{-\frac12}\right)^l\quad\text{for }1\le l\le L.\]
Set
\[Y=\frac{\sqrt3}{2}e^{AB}.\]
Since $(1+t)^{\frac1t}<e$ for $t>0$,
\begin{equation}\label{eq:ybd}
y_l\le\frac{\sqrt3}{2}\left(1+Ak^{-\frac12}\right)^{Bk^\frac12}\le Y\quad\text{for }0\le l\le L.
\end{equation}
Next, we determine the $x$-coordinates. Set
\[x_j=jAk^{-\frac12}\quad\text{and}\quad J_l=\left\lfloor \frac{(1-2\delta)k^\frac12}{2Ay_l} \right\rfloor.\]
On the line segment
\[\left\{x+iy_l:-\frac12<x<\frac12\right\},\]
define the points
\[z_{j,l}=y_lx_j+iy_l\quad\text{for }-J_l\le j\le J_l.\]
\begin{rmk}
The hyperbolic length of the horizontal segment between $z_{j,l}$ and $z_{j',l}$ is
\[|j-j'|Ak^{-\frac12}.\]
So the points are spaced at the scale $k^{-\frac12}$ in the hyperbolic metric, and the parameter $A$ controls the spacing.
\end{rmk}

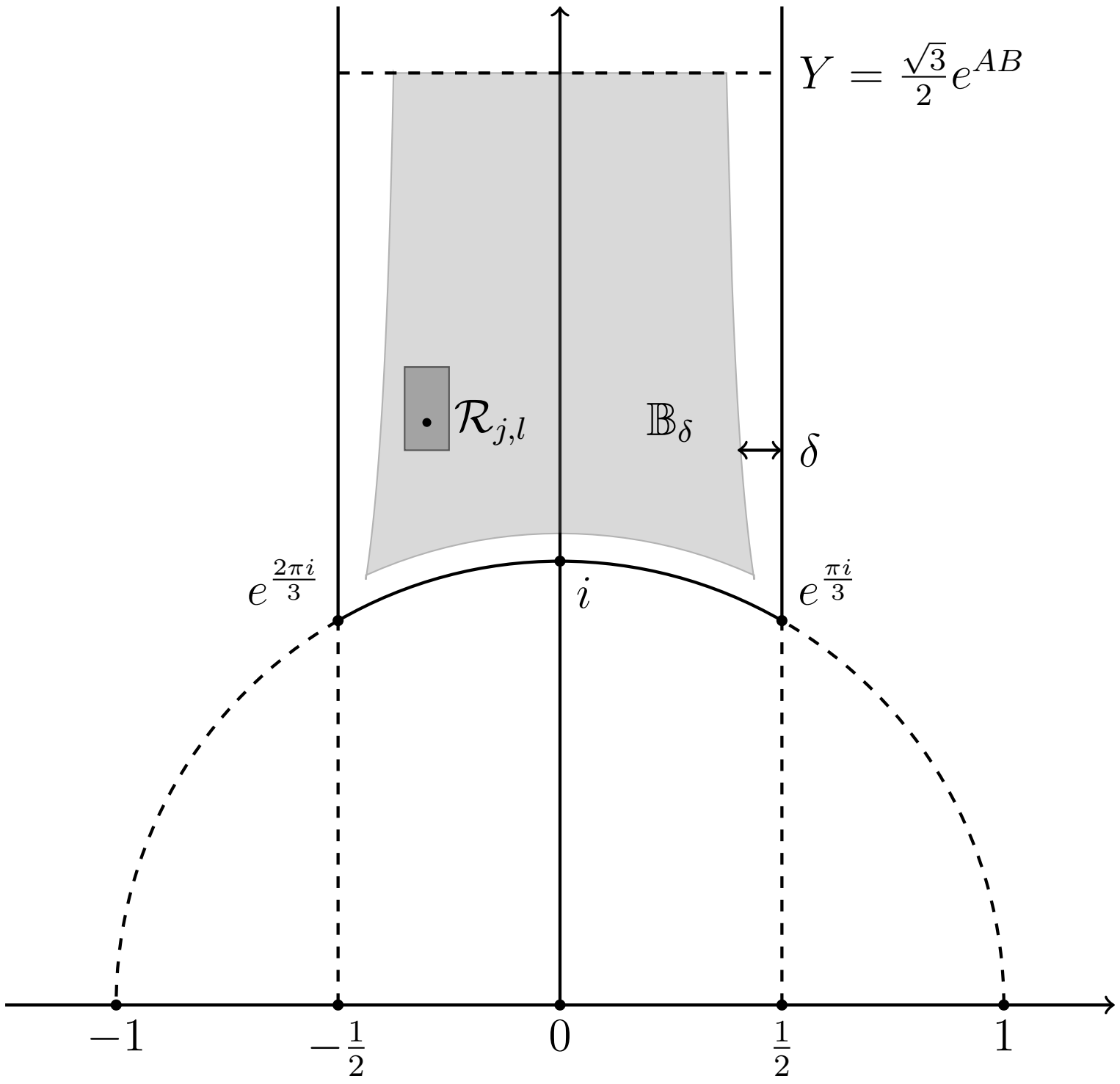
\begin{figure}[H]
\begin{tikzpicture}[]
\draw[->,thick] (-5,0) -- (5,0);
\draw[->,thick] (0,0) -- (0,9);
\draw[-,thick,dashed] (2,0) -- (2,3.464);
\draw[-,thick,dashed] (-2,0) -- (-2,3.464);
\draw[-,thick] (2,3.464) -- (2,9);
\draw[-,thick] (-2,3.464) -- (-2,9);

\draw[-,thick,dashed] (4,0) arc (0:60:4);
\draw[-,thick] (2,3.4641) arc (60:120:4);
\draw[-,thick,dashed] (-2,3.464) arc (120:180:4);

\draw[fill=gray, opacity=0.3,domain=-1.5:1.5] plot(\x,8.4) -- plot[domain=1.55:1.75](\x,{1/(\x-1.36)+1.27}) -- plot[domain=1.75:-1.75](\x,{sqrt(18.0625-\x*\x)}) -- plot[domain=-1.75:-1.5](\x,{-1/(\x+1.36)+1.27}) -- cycle;

\draw[fill=gray,opacity=0.6] (-1,5.75) rectangle (-1.4,5);

\fill (-1.2,5.25) circle (.04cm);
\draw (-1.1,5.25) node[right]{$\Rc_{j,l}$};
\draw (1,5.25) node[]{$\B_\delta$};
\draw[-,thick,dashed] (-2,8.4) -- (2,8.4) node[right]{$Y=\frac{\sqrt3}{2}e^{AB}$};

\draw[<->,thick] (1.6,5) -- (2,5) node[right] {$\delta$};

\fill (0,0) circle (.05cm) node[below] {$0$};
\fill (2,0) circle (.05cm) node[below] {$\frac12$};
\fill (-2,0) circle (.05cm) node[below] {$-\frac12$};
\fill (4,0) circle (.05cm) node[below] {$1$};
\fill (-4,0) circle (.05cm) node[below] {$-1$};
\fill (0,4) circle (.05cm) node[below right] {$i$};
\fill (2,3.464) circle (.05cm) node[above right] {$e^{\frac{\pi i}{3}}$};
\fill (-2,3.464) circle (.05cm) node[above left] {$e^{\frac{2\pi i}{3}}$};
\end{tikzpicture}
\caption{One Euclidean rectangle $\Rc_{j,l}$ (illustrated in darker gray) and the region $\B_\delta$ (illustrated in gray).}\label{fig:grid}
\end{figure}

Define
\begin{equation}\label{eq:Bdelta}
\B_\delta=\left\{z=x+iy\in\Fc:d_\Hb(z,\partial\Fc)\ge\delta\text{ and }y\le Y\right\}.
\end{equation}
The elliptic points $e_1,e_2,e_3$ lie on $\partial\Fc$. So if $z=x+iy\in\B_\delta$, then $d_\Hb(z,e_j)\ge\delta$ for $j=1,2,3$. By \eqref{eq:u},
\[u\left(z,e_j\right)=\frac12\left(\cosh d_\Hb\left(z,e_j\right)-1\right)\ge\frac14d_\Hb\left(z,e_j\right)^2.\]
Since $y\ge\frac{\sqrt3}{2}$ and $\Imr e_j\ge\frac{\sqrt3}{2}$, it follows that
\[|z-e_j|^2=4y\cdot\Imr e_j\cdot u\left(z,e_j\right)\ge\frac34\delta^2.\]
Hence,
\begin{equation}\label{eq:BD}
\B_\delta\subset\Fc_{\frac\delta2}.
\end{equation}
We select only the points $z_{j,l}$ in $\B_\delta$. The points $z_{j,0}$ satisfy $|z_{j,0}|<1$, so they are not in $\Fc$. Define the index set
\[I_k=\left\{(j,l):1\le l\le L,\ -J_l\le j\le J_l,\ z_{j,l}\in\B_\delta\right\}.\]
Throughout the section, sums over $(j,l)$ range over $I_k$. To estimate the number of points selected, define for $1\le l\le L$ and $-J_l\le j\le J_l$ the Euclidean rectangle
\[\Rc_{j,l}=\left\{z=x+iy:\left|x-y_lx_j\right|\le\frac12y_lAk^{-\frac12},\ y_{l-1}+\frac12y_{l-1}Ak^{-\frac12}\le y\le y_l+\frac12y_lAk^{-\frac12}\right\}.\]
See Figure \ref{fig:grid}.

Each $\Rc_{j,l}$ contains exactly one of the points, namely $z_{j,l}$, and has hyperbolic diameter $O(Ak^{-\frac12})$. Moreover, the hyperbolic area of $\Rc_{j,l}$ is
\begin{equation}\label{eq:Rarea}
\mu\left(\Rc_{j,l}\right)=y_lAk^{-\frac12}\cdot\left(\frac{1}{y_{l-1}+\frac12y_{l-1}Ak^{-\frac12}}-\frac{1}{y_l+\frac12y_lAk^{-\frac12}}\right)=\frac{A^2k^{-1}}{1+\frac12Ak^{-\frac12}}.
\end{equation}
On the one hand, if $(j,l)\in I_k$, then $\Rc_{j,l}\subset\Fc$ for $k$ sufficiently large, since $z_{j,l}\in\B_\delta$. Hence,
\begin{equation}\label{eq:upper}
\#I_k\le\frac{\mu(\Fc)}{\frac{A^2k^{-1}}{1+\frac12Ak^{-\frac12}}}=\frac\pi3\cdot\frac{1+\frac12Ak^{-\frac12}}{A^2k^{-1}}=\frac{\pi k}{3A^2}+O\left(k^{\frac12}\right).
\end{equation}
On the other hand, the vertical sides of $\Fc$ below the height $Y$ have hyperbolic length
\[\log\frac{2Y}{\sqrt3}=AB,\]
and the arc in $\partial\Fc$ has bounded hyperbolic length. So
\begin{align*}
\mu\left(\Fc\setminus\B_\delta\right)&=\mu\left(\{z\in\Fc:\Imr z<Y\}\setminus\B_\delta\right)+\mu\left(\{z\in\Fc:\Imr z\ge Y\}\right)\\
&=O\left((1+AB)\delta\right)+\frac1Y\\
&=O\left((1+AB)\delta\right)+O\left(e^{-AB}\right).
\end{align*}
Hence,
\[\mu\left(\B_\delta\right)=\mu(\Fc)-\mu\left(\Fc\setminus\B_\delta\right)=\frac\pi3+O\left((1+AB)\delta\right)+O\left(e^{-AB}\right).\]
All $\Rc_{j,l}$ have the same hyperbolic area \eqref{eq:Rarea} and are pairwise disjoint up to sets of measure zero. For $k$ sufficiently large, the rectangles $\Rc_{j,l}$ with $1\le l\le L$ and $-J_l\le j\le J_l$ cover the region
\[\left\{x+iy:|x|\le\frac12-\frac32\delta\text{ and }y_0\left(1+Ak^{-\frac12}\right)\le y\le\frac Y2\right\}.\]
This region contains
\[\B_{2\delta}\cap\left\{z\in\Fc:\Imr z\le\frac Y2\right\},\]
since
\[\frac12-|x|\ge y\sinh2\delta\ge\sqrt3\delta\quad\text{for }z=x+iy\in\B_{2\delta}.\]
Moreover, each rectangle that meets $\B_{2\delta}$ has its center in $\B_\delta$. Hence,
\[\bigcup_{(j,l)\in I_k}\Rc_{j,l}\supset\B_{2\delta}\cap\left\{z\in\Fc:\Imr z\le\frac Y2\right\}.\]
Notice that
\[\mu\left(\left\{z\in\Fc:\Imr z\ge\frac Y2\right\}\right)=\frac2Y=O\left(e^{-AB}\right).\]
It then follows that
\begin{equation}\label{eq:lower}
\begin{aligned}
\#I_k&\ge\left[\frac\pi3+O\left((1+AB)\delta\right)+O\left(e^{-AB}\right)\right]\cdot\frac{1+\frac12Ak^{-\frac12}}{A^2k^{-1}}\\
&=\frac{\pi k}{3A^2}+O\left((1+AB)k\delta\right)+O\left(ke^{-AB}\right)+O\left(k^{\frac12}\right).
\end{aligned}
\end{equation}
We use this lower bound in \eqref{eq:tN}.

\subsection{Almost orthogonality}\label{sec:almost}
For $(j,l)\in I_k$, set
\[\Phi^k_{j,l}(w)=\frac{\Pi_k\left(w,z_{j,l}\right)}{\sqrt{\Pi_k\left(z_{j,l},z_{j,l}\right)}}\quad\text{for }w\in\Fc.\]
As in Section \ref{sec:peak}, $\|\Phi^k_{j,l}\|_{L^2(\Fc)}=1$ for all $(j,l)$, and these functions are almost orthogonal for distinct indices $(j,l)$. To quantify this approximate orthogonality, fix $(j_0,l_0)\in I_k$. Then
\[\sum_{(j,l)\ne\left(j_0,l_0\right)}\left|\left\langle\Phi^k_{j_0,l_0},\Phi^k_{j,l}\right\rangle_{L^2(\Fc)}\right|=\sum_{(j,l)}\left|\frac{\Pi_k\left(z_{j,l},z_{j_0,l_0}\right)}{\sqrt{\Pi_k\left(z_{j_0,l_0},z_{j_0,l_0}\right)\Pi_k\left(z_{j,l},z_{j,l}\right)}}\right|-1.\]
By \eqref{eq:ybd}, $y_l\le Y$ for $0\le l\le L$. By \eqref{eq:BD}, all $z_{j,l}$ with $(j,l)\in I_k$ lie in $\Fc_{\frac\delta2}$. So Proposition \ref{prop:on} with $\frac\delta2$ in place of $\delta$ gives
\begin{align*}
\sqrt{\Pi_k\left(z_{j_0,l_0},z_{j_0,l_0}\right)\Pi_k\left(z_{j,l},z_{j,l}\right)}&=\frac{k-1}{4\pi}+k\cdot O\left(e^{-\frac{c_0k\delta^2}{4}}+Y\exp\left[-\frac{k}{17Y^2}\right]\right)\\
&=\frac{k-1}{4\pi}+O\left(e^{-c_1k}\right),
\end{align*}
where $c_1=c_1(A,B,\delta)>0$. Here, we used that $ye^{-\frac{k}{17y^2}}$ is increasing in $y$.

Using the representation of $\Pi_k$ by $R_k$ in \eqref{eq:Bergman}, we obtain
\begin{align*}
&\quad\sum_{(j,l)\ne\left(j_0,l_0\right)}\left|\left\langle\Phi^k_{j_0,l_0},\Phi^k_{j,l}\right\rangle_{L^2(\Fc)}\right|\\
&=\sum_{(j,l)}\left|\frac{\frac{k-1}{4\pi}\cdot\frac{R_k\left(z_{j,l},z_{j_0,l_0}\right)}{2}}{\frac{k-1}{4\pi}+O\left(e^{-c_1k}\right)}\right|-1\\
&\le\left[1+O\left(e^{-c_1k}\right)\right]\left(\sum_{\left|z_{j,l}-z_{j_0,l_0}\right|\le c_0\ve}+\sum_{\left|z_{j,l}-z_{j_0,l_0}\right|>c_0\ve}\right)\left|\frac{R_k\left(z_{j,l},z_{j_0,l_0}\right)}{2}\right|-1,
\end{align*}
where we set
\[\ve=k^{-\frac25}.\]

We first treat the terms with $|z_{j,l}-z_{j_0,l_0}|>c_0\ve$. Since $y_l,y_{l_0}\le Y$, \eqref{eq:u} gives
\[\sinh\frac{d_\Hb\left(z_{j,l},z_{j_0,l_0}\right)}{2}=\frac{\left|z_{j,l}-z_{j_0,l_0}\right|}{2\sqrt{y_ly_{l_0}}}\ge\frac{c_0\ve}{2Y}.\]
Hence,
\[d_\Hb\left(z_{j,l},z_{j_0,l_0}\right)\ge\frac{c_0\ve}{3Y}.\]
Since $z_{j_0,l_0}\in\B_\delta$ and $\delta\ge\frac{c_0\ve}{3Y}$, (i) of Lemma \ref{lemma:sep} gives
\[d_\Gamma\left(z_{j,l},z_{j_0,l_0}\right)\ge\frac{c_0\ve}{3Y}.\]
So Proposition \ref{prop:off} with $d_0=\frac{c_0\ve}{3Y}\le1$ and \eqref{eq:Bergman} give
\[\left|R_k\left(z_{j,l},z_{j_0,l_0}\right)\right|=\frac{8\pi}{k-1}\left|\Pi_k\left(z_{j,l},z_{j_0,l_0}\right)\right|\le16\pi C_0Y\exp\left[-\frac{c_0^2k\ve^2}{81Y^2}\right]\le C_1e^{-c_2k^{\frac15}},\]
where $C_1=C_1(A,B)>0$ and $c_2=c_2(A,B)>0$.

We next treat the terms with $|z_{j,l}-z_{j_0,l_0}|\le c_0\ve$. Then $|y_l-y_{l_0}|\le c_0\ve$. Since $y_l,y_{l_0}\ge\frac{\sqrt3}{2}$,
\[\left|l-l_0\right|\log\left(1+Ak^{-\frac12}\right)=\left|\log\frac{y_l}{y_{l_0}}\right|\le\frac{2}{\sqrt3}\left|y_l-y_{l_0}\right|\le\frac{2c_0\ve}{\sqrt3}.\]
Hence,
\begin{equation}\label{eq:ve}
\left|l-l_0\right|=O\left(\ve k^\frac12\right)=O\left(k^\frac{1}{10}\right)\quad\text{and}\quad\left(1+Ak^{-\frac12}\right)^{l-l_0}=1+O(\ve).
\end{equation}
To estimate the principal term in \eqref{eq:off}, write $z=x+iy$ and $w=s+it$. Then
\begin{align*}
\left|\frac{2i\sqrt{yt}}{z-\ol{w}}\right|^k&=\left|\frac{(x-s)+i(y+t)}{2\sqrt{yt}}\right|^{-k}\\
&=\left(\frac{(x-s)^2}{4yt}+\frac{(y+t)^2}{4yt}\right)^{-\frac k2}\\
&=\left(1+\frac{|z-w|^2}{4yt}\right)^{-\frac k2}\\
&\le\exp\left[-\frac{k|z-w|^2}{8yt}+\frac{k|z-w|^4}{64y^2t^2}\right].
\end{align*}
For $|z_{j,l}-z_{j_0,l_0}|\le c_0\ve$, the last term in the exponent is $O(k\ve^4)=O(k^{-\frac35})$. By \eqref{eq:ve},
\begin{align*}
&\frac{\left|z_{j,l}-z_{j_0,l_0}\right|^2}{y_ly_{l_0}}\\
&=\frac{\left|y_lx_{j}-y_{l_0}x_{j_0}\right|^2+\left|y_{l}-y_{l_0}\right|^2}{y_ly_{l_0}}\\
&=\frac{\left|\frac{y_l}{y_{l_0}}x_{j}-x_{j_0}\right|^2+\left|\frac{y_l}{y_{l_0}}-1\right|^2}{\frac{y_l}{y_{l_0}}}\\
&=\frac{\left|\left(1+Ak^{-\frac12}\right)^{l-l_0}jAk^{-\frac12}-j_0Ak^{-\frac12}\right|^2+\left|\left(1+Ak^{-\frac12}\right)^{l-l_0}-1\right|^2}{\left(1+Ak^{-\frac12}\right)^{l-l_0}}\\
&=\frac{A^2k^{-1}\left(j-j_0\left(1+Ak^{-\frac12}\right)^{l_0-l}\right)^2\left(1+Ak^{-\frac12}\right)^{2\left(l-l_0\right)}+A^2k^{-1}\left(l-l_0\right)^2\left(1+O(\ve)\right)}{1+O(\ve)}\\
&=A^2k^{-1}\left(j-j_0\left(1+Ak^{-\frac12}\right)^{l_0-l}\right)^2+A^2k^{-1}\left(l-l_0\right)^2+O\left(\ve^3\right).
\end{align*}
Let
\[\theta(t,x)=\sum_{n\in\Z}e^{-\pi t(n+x)^2}\]
be the classical theta series. By the Poisson summation formula,
\[\theta(t,x)=\frac{1}{\sqrt t}\sum_{n\in\Z}e^{-\frac{\pi n^2}{t}}e^{2\pi inx}.\]
It then follows that
\[\theta(t,x)\le\theta(t,0)\quad\text{for all }x\in\R.\]
Set
\[x_l=j_0\left(1+Ak^{-\frac12}\right)^{l_0-l}.\]
Since $k\ve^3=k^{-\frac15}$, we obtain
\begin{align*}
&\sum_{\left|z_{j,l}-z_{j_0,l_0}\right|\le c_0\ve}\left|\frac{2i\sqrt{y_ly_{l_0}}}{z_{j,l}-\ol{z_{j_0,l_0}}}\right|^k\\
&\le\sum_{\left|z_{j,l}-z_{j_0,l_0}\right|\le c_0\ve}\exp\left[-\frac{A^2}{8}\left(j-x_l\right)^2-\frac{A^2}{8}\left(l-l_0\right)^2+O\left(k^{-\frac15}\right)\right]\\
&\le\left[1+O\left(k^{-\frac15}\right)\right]\sum_{l\in\Z}\exp\left[-\frac{A^2}{8}\left(l-l_0\right)^2\right]\sum_{j\in\Z}\exp\left[-\frac{A^2}{8}\left(j-x_l\right)^2\right]\\
&=\left[1+O\left(k^{-\frac15}\right)\right]\sum_{l\in\Z}\exp\left[-\frac{A^2}{8}\left(l-l_0\right)^2\right]\theta\left(\frac{A^2}{8\pi},-x_l\right)\\
&\le\left[1+O\left(k^{-\frac15}\right)\right]\theta\left(\frac{A^2}{8\pi},-l_0\right)\theta\left(\frac{A^2}{8\pi},0\right)\\
&=\left[1+O\left(k^{-\frac15}\right)\right]\theta\left(\frac{A^2}{8\pi},0\right)^2.
\end{align*}
Here, we used $\theta(t,-l_0)=\theta(t,0)$, since $l_0\in\Z$.

We finally estimate the remainder terms in \eqref{eq:off}. For $|z_{j,l}-z_{j_0,l_0}|\le c_0\ve$, we apply \eqref{eq:off} with $z=z_{j,l}\in\Fc_{\frac\delta2}$ and $\frac\delta2$ in place of $\delta$, which is possible since $c_0\ve\le\frac{c_0\delta}{2}$. Since $y_l\le Y$, the remainder is
\[O\left(e^{-\frac{c_0k\delta^2}{4}}+Ye^{-\frac{k}{17Y^2}}\right)=O\left(e^{-c_1k}\right),\]
after decreasing $c_1$ if necessary. Combining the estimates above with the upper bound \eqref{eq:upper} for $\#I_k$, we obtain
\begin{align*}
&\sum_{(j,l)\ne\left(j_0,l_0\right)}\left|\left\langle\Phi^k_{j_0,l_0},\Phi^k_{j,l}\right\rangle_{L^2(\Fc)}\right|\\
&\le\left[1+O\left(e^{-c_1k}\right)\right]\left\{\left[1+O\left(k^{-\frac15}\right)\right]\theta\left(\frac{A^2}{8\pi},0\right)^2+O\left(ke^{-c_1k}\right)+O\left(ke^{-c_2k^{\frac15}}\right)\right\}-1\\
&=\left[1+O\left(k^{-\frac15}\right)\right]\theta\left(\frac{A^2}{8\pi},0\right)^2-1.
\end{align*}
Take
\[A^2=12.6652.\]
Notice that
\[e^{-\frac{A^2}{8}}<0.2053273\quad\text{and}\quad e^{-\frac{A^2}{2}}<0.0017775.\]
Moreover,
\[\sum_{n\ge3}e^{-\frac{A^2n^2}{8}}\le\sum_{n\ge3}e^{-\frac{3A^2n}{8}}=\frac{e^{-\frac{9A^2}{8}}}{1-e^{-\frac{3A^2}{8}}}<0.0000007.\]
Hence,
\[\theta\left(\frac{A^2}{8\pi},0\right)=1+2\sum_{n\ge1}e^{-\frac{A^2n^2}{8}}<1.4142110,\quad\text{so}\quad\theta\left(\frac{A^2}{8\pi},0\right)^2<1.999993<2.\]
Therefore,
\begin{equation}\label{eq:almost}
\eta:=\sup_{(j_0,l_0)\in I_k}\sum_{(j,l)\ne\left(j_0,l_0\right)}\left|\left\langle\Phi^k_{j_0,l_0},\Phi^k_{j,l}\right\rangle_{L^2(\Fc)}\right|\le\theta\left(\frac{A^2}{8\pi},0\right)^2-1+O\left(k^{-\frac15}\right)\le1-4\cdot10^{-6},
\end{equation}
provided that $k\ge K$ for some $K=K(A,B,\delta)>0$.

\begin{rmk}
The condition
\[\theta\left(\frac{A^2}{8\pi},0\right)^2<2\text{ requires }A^2>12.6651,\]
since $\theta(t,0)$ is decreasing in $t$,
so that
\[\frac{4\pi}{A^2}<0.99221.\]
Hence, the density $99.2\%$ in Theorem \ref{thm:Bdd} is close to the limit of the present construction.
\end{rmk}

We estimate $\#I_k$ by \eqref{eq:lower}. Since $N_k=\frac{k}{12}+O(1)$,
\begin{equation}\label{eq:tN}
\frac{\#I_k}{N_k}\ge\frac{4\pi}{A^2}+O\left((1+AB)\delta\right)+O\left(e^{-AB}\right)+O\left(k^{-\frac12}\right)\ge0.992.
\end{equation}
Here, we chose $B$ sufficiently large, then $\delta$ sufficiently small depending on $B$, and then $k$ sufficiently large.

\subsection{Orthogonality and linear combinations}\label{sec:ortho}
In Section \ref{sec:almost}, we constructed the functions $\Phi^k_{j,l}$ in $L^2(\Fc)$ for $(j,l)\in I_k$. We now fix $A$, $B$, and $\delta$ as in Section \ref{sec:almost}. For notational simplicity, we omit the subscript and superscript $k$ in the following discussion. Let $N=\tilde N_k=\#I_k$, so that $N\ge0.992N_k$ by \eqref{eq:tN}. Relabel the points as $\{z_n\}_{n=1}^N$ and the functions as $\{\Phi_n\}_{n=1}^{N}$, which are almost orthogonal in the sense of \eqref{eq:almost}.

We modify $\{\Phi_n\}_{n=1}^{N}$ into an orthonormal set $\{\Psi_n\}_{n=1}^{N}$ in $L^2(\Fc)$, which can be viewed as a perturbation of the original set. We then apply a standard argument involving linear combinations to construct an orthonormal set of uniformly bounded functions $\{U_n\}_{n=1}^{N}$ in $L^2(\Fc)$. This approach follows Shiffman \cite[Sections 3.2 and 3.3]{Sh} for holomorphic sections on compact manifolds, and also Han \cite{Ha1} for spherical harmonics on $\Sb^2$. In the present setting, however, it is necessary to estimate the behavior of the functions near elliptic points and the cusp. We omit parts coinciding with \cite{Sh} and present only components relevant to these estimates.

\begin{lemma}\label{lemma:F}
Define $F:\C^N\to L^2(\Fc)$ by
\[F(p)=\sum_{1\le n\le N}p_n\Phi_n\quad\text{for }p=\left(p_1,\dots,p_N\right)\in\C^N.\]
Then
\[\|F\|_{\ell_N^\infty\to L^\infty(\Fc)}\ll k^\frac12,\quad\text{where }\|p\|_{\ell_N^\infty}=\max_{1\le n\le N}|p_n|.\]
\end{lemma}

\begin{proof}
Let $p\in\ell_N^\infty$. Without loss of generality, assume that $\|p\|_{\ell_N^\infty}=1$. Write
\[\Phi=\sum_{1\le n\le N}p_n\Phi_n.\]
Recall from Section \ref{sec:pt} that $z_n\in\B_\delta$, where $\B_\delta$ is defined in \eqref{eq:Bdelta}, so that
\[\frac{\sqrt3}{2}\le\Imr z_n\le Y.\]
We estimate $\Phi(w)$ for $w=s+it\in\Fc$ in two cases: $t<2Y$ and $t\ge2Y$.

\noindent\textbf{Case 1}. $t<2Y$. Since $\|p\|_{\ell_N^\infty}=1$,
\[|\Phi(w)|\le\sum_{1\le n\le N}\left|\Phi_n(w)\right|.\]
By \eqref{eq:Phiatcenter}, $\Pi_k(z_n,z_n)\asymp k$. So by \eqref{eq:Bergman},
\[\sum_{1\le n\le N}\left|\Phi_n(w)\right|\ll k^{-\frac12}\sum_{1\le n\le N}\left|\Pi_k\left(w,z_n\right)\right|\ll k^\frac12\sum_{1\le n\le N}\left|R_k\left(z_n,w\right)\right|.\]
We estimate the last sum as in Section \ref{sec:almost}, with $z_{j_0,l_0}$ replaced by $w$ and $Y$ replaced by $2Y$. For the terms with $|z_n-w|>c_0\ve$, we apply (i) of Lemma \ref{lemma:sep} with $z_n\in\B_\delta$. For the terms with $|z_n-w|\le c_0\ve$, we apply \eqref{eq:off} with $z=z_n$. The computation of the principal term holds with $(1+Ak^{-\frac12})^{l_0}$ replaced by $\frac{2t}{\sqrt3}$ and $j_0$ replaced by a real number, and the bound $\theta(\frac{A^2}{8\pi},x)\le\theta(\frac{A^2}{8\pi},0)$ applies to both sums. Hence, the last sum is $O(1)$, and $|\Phi(w)|\ll k^{\frac12}$. This completes Case 1.

\noindent\textbf{Case 2}. $t\ge 2Y$. Let
\[\gamma=\begin{pmatrix}
a & b\\
c & d
\end{pmatrix}\in\Gamma.\]
If $c=0$, then $\Imr\gamma w=t$. If $c\ne0$, then $|cw+d|\ge|c|t\ge t$, so
\[\Imr\gamma w=\frac{t}{|cw+d|^2}\le\frac1t.\]
Notice that
\[d_\Hb(z,w)\ge\left|\log\frac{\Imr z}{\Imr w}\right|,\quad\frac{\sqrt3}{2}\le\Imr z_n\le Y,\quad Y\ge\frac{2}{\sqrt3}.\]
It follows in both cases that
\[d_\Hb\left(\gamma w,z_n\right)\ge\log\frac tY.\]
Hence,
\[d_\Gamma\left(w,z_n\right)\ge\log\frac tY\ge\log2\quad\text{for all }1\le n\le N.\]
By Proposition \ref{prop:off} with $d_0=\log2$ and \eqref{eq:Phiatcenter}, since $\Imr z_n\le Y$,
\[\left|\Phi_n(w)\right|=\frac{\left|\Pi_k\left(w,z_n\right)\right|}{\sqrt{\Pi_k\left(z_n,z_n\right)}}\ll k^\frac12e^{-c_3k},\quad\text{where }c_3=\frac{(\log2)^2}{9}.\]
Since $N\ll k$,
\[|\Phi(w)|\ll k^\frac32e^{-c_3k}\ll e^{-c_4k}\]
for some constant $c_4>0$.
\end{proof}

By \eqref{eq:almost}, the family $\{\Phi_n\}_{n=1}^{N}$ is almost orthogonal. Define the Gram matrix
\[\Delta=\left(\left\langle\Phi_n,\Phi_j\right\rangle_{L^2(\Fc)}\right)_{n,j=1}^N.\]
Then
\[\Delta_{nn}=\left\|\Phi_n\right\|_{L^2(\Fc)}^2=1\quad\text{and}\quad\sup_{1\le n\le N}\sum_{1\le j\le N,j\ne n}\left|\Delta_{nj}\right|\le\eta<1.\]
So $\Delta$ is strictly diagonally dominant. In particular, $\Delta$ is Hermitian and positive definite. Denote by $W$ the matrix $\Delta^{-\frac12}$. By Shiffman \cite[Equation 3.16]{Sh},
\begin{equation}\label{eq:B}
\|W\|_{\ell_N^\infty\to\ell_N^\infty}\le\frac{1}{\sqrt{1-\eta}}.
\end{equation}
We then define
\[\Psi_n=\sum_{1\le j\le N}W_{nj}\Phi_j\]
and
\[U_n=\frac{1}{\sqrt N}\sum_{1\le l\le N} e^{\frac{2\pi inl}{N}}\Psi_l.\]
Since $W$ is Hermitian and $W\Delta W=\Id$, the set $\{\Psi_n\}_{n=1}^N$ is orthonormal in $L^2(\Fc)$. Set
\[u_n(z)=y^{-\frac k2}U_n(z)\quad\text{for }n=1,\dots,N.\]
The set $\{u_n\}_{n=1}^N$ is an orthonormal set of uniformly bounded forms, as stated in Theorem \ref{thm:Bdd}.

\begin{proof}[Proof of Theorem \ref{thm:Bdd}]
By \eqref{eq:tN}, $N\ge0.992N_k$, which proves (i). Orthonormality follows from
\[\left\langle U_n,U_m\right\rangle_{L^2(\Fc)}=\frac1N\sum_{1\le l\le N}e^{\frac{2\pi i(n-m)l}{N}}=\begin{cases}
1,&\text{if } n=m,\\
0,&\text{if } n\ne m.
\end{cases}\]
Uniform boundedness follows from Lemma \ref{lemma:F} and \eqref{eq:B}:
\begin{align*}
\left\|U_n\right\|_{L^\infty(\Fc)}
&= \left\|\frac{1}{\sqrt N}\sum_{1\le l\le N} e^{\frac{2\pi inl}{N}} \Psi_l\right\|_{L^\infty(\Fc)} \\
&= \left\|\frac{1}{\sqrt N} \sum_{1\le l\le N} e^{\frac{2\pi inl}{N}} \sum_{1\le j\le N} W_{lj}\Phi_j \right\|_{L^\infty(\Fc)} \\
&= \left\|\frac{1}{\sqrt N} \sum_{1\le j\le N} \left(\sum_{1\le l\le N} W_{lj} e^{\frac{2\pi inl}{N}}\right) \Phi_j \right\|_{L^\infty(\Fc)} \\
&\le \frac{1}{\sqrt N} \|F\|_{\ell^\infty_N\to L^\infty(\Fc)} \cdot \|W^\tr\|_{\ell_N^\infty\to\ell_N^\infty} \\
&\ll 1.
\end{align*}
Here, we used that
\[\left\|W^\tr\right\|_{\ell_N^\infty\to\ell_N^\infty}=\left\|\ol W\right\|_{\ell_N^\infty\to\ell_N^\infty}=\|W\|_{\ell_N^\infty\to\ell_N^\infty},\]
since $W$ is Hermitian, and that $N\gg k$ by \eqref{eq:lower}. This proves (ii).
\end{proof}

\begin{rmk}
By Case 2 in the proof of Lemma \ref{lemma:F}, the functions $U_n$ decay exponentially in $k$ high in the cusp: for $w=s+it$ with $t\ge2Y$,
\begin{equation}\label{eq:uatcusp}
|U_n(w)|\ll e^{-c_4 k}\quad\text{for }n=1,\dots,N.
\end{equation}
\end{rmk}

\section{Proof of Theorem \ref{thm:equid}}\label{sec:equid}
In this section, we modify the construction in Section \ref{sec:Bdd} to obtain cusp forms that are equidistributed on $\Fc$. The spacing of the points now depends on $k$. Moreover, in Section \ref{sec:equidpt}, we choose the points so that the associated rectangles have the same hyperbolic area and cover $\Fc$ up to a set of measure $O(k^{-\frac12}\sqrt{\log k})$. Throughout the section, we assume that $k$ is sufficiently large. For the remaining finitely many even integers $k\ge12$ with $k\ne14$, Theorem \ref{thm:equid} holds with $M_k=1$ and any $u\in\Sc_k$ with $\|y^\frac k2u\|_{L^2(\Fc)}=1$, after enlarging the implied constants.

The parameters governing the placement of the centers of the peak forms are chosen as follows.
\begin{itemize}
\item Set
\[A=a\sqrt{\log k},\]
where $a>1$ is a sufficiently large absolute constant, as specified in \eqref{eq:a}.
\item Set
\[\delta=bk^{-\frac12}\sqrt{\log k},\]
where $b\ge4a$ is a sufficiently large absolute constant, as specified in \eqref{eq:b}.
\end{itemize}
Set
\[Y=\frac1\delta=\frac{k^\frac12}{b\sqrt{\log k}}.\]
Then
\begin{equation}\label{eq:AY}
AYk^{-\frac12}=\frac ab\le\frac14\quad\text{and}\quad Ak^{-\frac12}=\frac ab\cdot\delta\le\frac\delta4.
\end{equation}
In particular, $Ak^{-\frac12}\to0$ and $Y\to\infty$ as $k\to\infty$.

\subsection{Equidistribution of points}\label{sec:equidpt}
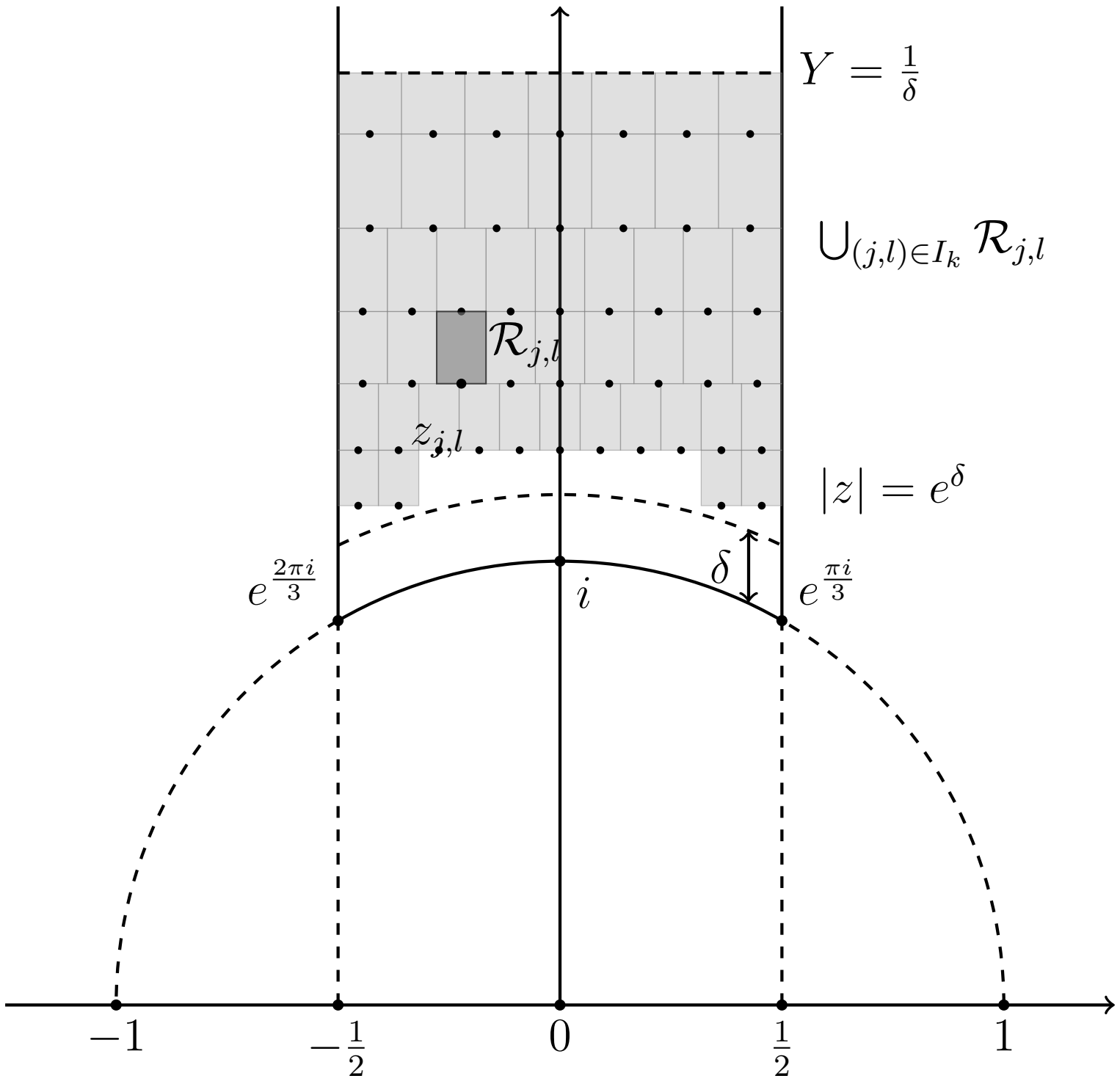
\begin{figure}[H]
\centering
\begin{tikzpicture}[]
\draw[->,thick] (-5,0) -- (5,0);
\draw[->,thick] (0,0) -- (0,9);
\draw[-,thick,dashed] (2,0) -- (2,3.464);
\draw[-,thick,dashed] (-2,0) -- (-2,3.464);
\draw[-,thick] (2,3.464) -- (2,9);
\draw[-,thick] (-2,3.464) -- (-2,9);
\draw[-,thick,dashed] (4,0) arc (0:60:4);
\draw[-,thick] (2,3.4641) arc (60:120:4);
\draw[-,thick,dashed] (-2,3.464) arc (120:180:4);
\foreach \yl/\yu/\N in {3.464/4.05/13,4.05/4.50/13,4.50/5.00/11,5.00/5.60/11,5.60/6.25/9,6.25/7.00/9,7.00/7.85/7,7.85/8.40/7}{
  \pgfmathtruncatemacro{\Nmax}{\N-1}
  \foreach \j in {0,...,\Nmax}{
    \pgfmathsetmacro{\xl}{-2+4*\j/\N}
    \pgfmathsetmacro{\xr}{-2+4*(\j+1)/\N}
    \pgfmathsetmacro{\xc}{-2+4*(\j+0.5)/\N}
    \pgfmathsetmacro{\dmin}{max(0,abs(\xc)-2/\N)}
    \pgfmathtruncatemacro{\keep}{(\yl*\yl+\dmin*\dmin>4.60*4.60)?1:0}
    \ifnum\keep=1
      \fill[gray,opacity=0.24] (\xl,\yl) rectangle (\xr,\yu);
      \draw[gray,opacity=0.42,line width=0.25pt] (\xl,\yl) rectangle (\xr,\yu);
      \fill (\xc,\yl) circle (.035cm);
    \fi
  }
}
\draw[fill=gray,opacity=0.60] (-1.111,5.60) rectangle (-0.667,6.25);
\fill (-0.889,5.60) circle (.045cm);
\draw (-0.79,5.95) node[right]{$\Rc_{j,l}$};
\draw (-1.10,5.38) node[below]{$z_{j,l}$};

\draw[-,thick,dashed,domain=-2:2,samples=80] plot (\x,{sqrt(21.16-\x*\x)});
\draw (2.18,4.65) node[right]{$|z|=e^\delta$};
\draw (2.18,6.85) node[right]{$\bigcup_{(j,l)\in I_k}\Rc_{j,l}$};
\draw[-,thick,dashed] (-2,8.40) -- (2,8.40) node[right]{$Y=\frac1\delta$};
\draw[<->,thick] (1.70,3.63) -- (1.70,4.27) node[midway,left]{$\delta$};
\fill (0,0) circle (.05cm) node[below]{$0$};
\fill (2,0) circle (.05cm) node[below]{$\frac12$};
\fill (-2,0) circle (.05cm) node[below]{$-\frac12$};
\fill (4,0) circle (.05cm) node[below]{$1$};
\fill (-4,0) circle (.05cm) node[below]{$-1$};
\fill (0,4) circle (.05cm) node[below right]{$i$};
\fill (2,3.464) circle (.05cm) node[above right]{$e^{\frac{\pi i}{3}}$};
\fill (-2,3.464) circle (.05cm) node[above left]{$e^{\frac{2\pi i}{3}}$};
\end{tikzpicture}
\caption{The selected rectangles $\Rc_{j,l}$ (in light gray) and the corresponding points $z_{j,l}$ (black dots). One selected rectangle is illustrated in darker gray. Rectangles meeting the region $|z|<e^\delta$ are omitted. The drawing is schematic.}\label{fig:equidgrid}
\end{figure}

We first choose the $y$-coordinates inductively, so that the rectangles defined below have the same hyperbolic area. Set $y_0=\frac{\sqrt3}{2}$. For $l\ge0$ with $y_l\le Y$, set
\[J_l=\left\lfloor\frac{k^\frac12}{2Ay_l}-\frac12\right\rfloor,\]
and define $y_{l+1}$ by
\[\frac{1}{y_l}-\frac{1}{y_{l+1}}=2(2J_l+1)A^2k^{-1}.\]
Since $y_l\le Y$, the definition of $J_l$ and \eqref{eq:AY} give
\[\frac12\le1-2AYk^{-\frac12}\le(2J_l+1)y_lAk^{-\frac12}\le1.\]
Notice that
\[\log\frac{y_{l+1}}{y_l}=-\log\left(1-2(2J_l+1)y_lA^2k^{-1}\right).\]
Hence,
\begin{equation}\label{eq:rows}
Ak^{-\frac12}\le\frac{1}{(2J_l+1)y_l}\le2Ak^{-\frac12}\quad\text{and}\quad Ak^{-\frac12}\le\log\frac{y_{l+1}}{y_l}\le3Ak^{-\frac12}.
\end{equation}
Let $L$ be the largest integer such that $y_{L+1}\le Y$. By \eqref{eq:rows},
\[y_{L+1}\ge e^{-3Ak^{-\frac12}}Y\ge\frac Y2.\]
For $0\le l\le L$ and $-J_l\le j\le J_l$, define the points
\[z_{j,l}=\frac{j}{2J_l+1}+iy_l\]
and the Euclidean rectangles
\[\Rc_{j,l}=\left\{x+iy:\left|x-\frac{j}{2J_l+1}\right|\le\frac{1}{2\left(2J_l+1\right)}\text{ and }y_l\le y\le y_{l+1}\right\}.\]
For each $l$, the rectangles $\Rc_{j,l}$ with $-J_l\le j\le J_l$ tile the strip
\[\left\{x+iy:|x|\le\frac12\text{ and }y_l\le y\le y_{l+1}\right\}.\]
By \eqref{eq:rows}, each $\Rc_{j,l}$ contains $z_{j,l}$ and has hyperbolic diameter at most $5Ak^{-\frac12}$. Moreover, all $\Rc_{j,l}$ have the same hyperbolic area
\begin{equation}\label{eq:Rarea2}
\mu\left(\Rc_{j,l}\right)=\frac{1}{2J_l+1}\left(\frac{1}{y_l}-\frac{1}{y_{l+1}}\right)=2A^2k^{-1}.
\end{equation}
See Figure \ref{fig:equidgrid}.

The points are separated. Let $p\ne p'$ be two points in the set
\[\left\{z_{j,l}+n:0\le l\le L,\ -J_l\le j\le J_l,\ n\in\Z\right\}.\]
Then
\begin{equation}\label{eq:sep}
d_\Hb(p,p')\ge\left(1-Ak^{-\frac12}\right)Ak^{-\frac12}.
\end{equation}
Indeed, if $p$ and $p'$ lie in different rows $l<l'$, then by \eqref{eq:rows},
\[d_\Hb(p,p')\ge\log\frac{\Imr p'}{\Imr p}=\log\frac{y_{l'}}{y_l}\ge Ak^{-\frac12}.\]
If $p$ and $p'$ lie in the same row $l$, then
\[|p-p'|\ge\frac{1}{2J_l+1}.\]
So by \eqref{eq:u} and \eqref{eq:rows},
\[\sinh\frac{d_\Hb(p,p')}{2}=\frac{|p-p'|}{2y_l}\ge\frac{Ak^{-\frac12}}{2},\]
which gives \eqref{eq:sep}.

We select only the rectangles away from the unit circle. Define the index set
\[I_k=\left\{(j,l):0\le l\le L,\ -J_l\le j\le J_l,\text{ and }|z|\ge e^\delta\text{ for all }z\in\Rc_{j,l}\right\}.\]
If $(j,l)\in I_k$, then $\Rc_{j,l}\subset\Fc$. Moreover, the elliptic points $e_1,e_2,e_3$ lie on the unit circle. So if $(j,l)\in I_k$, then
\[\left|z_{j,l}-e_n\right|\ge\left|z_{j,l}\right|-1\ge e^\delta-1>\delta\quad\text{for }n=1,2,3.\]
Hence,
\begin{equation}\label{eq:GD}
z_{j,l}\in\Fc_\delta\quad\text{and}\quad\Imr z_{j,l}\le Y\quad\text{for }(j,l)\in I_k.
\end{equation}
Let $z\in\Fc$ with $|z|\ge e^{3\delta}$ and $\Imr z\le\frac Y2$. Since $y_0=\frac{\sqrt3}{2}$ and $y_{L+1}\ge\frac Y2$, the point $z$ lies in some $\Rc_{j,l}$ with $0\le l\le L$. Every point $w\in\Rc_{j,l}$ satisfies
\[d_\Hb(z,w)\le5Ak^{-\frac12}\le\frac54\delta\]
by \eqref{eq:AY}. So \eqref{eq:log} gives
\[|w|\ge e^{-\frac54\delta}|z|\ge e^\delta.\]
Hence, $(j,l)\in I_k$. Therefore,
\[\bigcup_{(j,l)\in I_k}\Rc_{j,l}\supset\left\{z\in\Fc:|z|\ge e^{3\delta}\text{ and }\Imr z\le\frac Y2\right\}.\]
Notice that
\[\mu\left(\left\{z\in\Fc:|z|<e^{3\delta}\right\}\right)=O(\delta)\quad\text{and}\quad\mu\left(\left\{z\in\Fc:\Imr z\ge\frac Y2\right\}\right)=\frac2Y=2\delta.\]
It then follows that
\begin{equation}\label{eq:DW}
\mu\left(\Fc\setminus\bigcup_{(j,l)\in I_k}\Rc_{j,l}\right)=O(\delta)=O\left(k^{-\frac12}\sqrt{\log k}\right).
\end{equation}
The rectangles $\Rc_{j,l}$ with $(j,l)\in I_k$ lie in $\Fc$, have the same hyperbolic area \eqref{eq:Rarea2}, and are pairwise disjoint up to sets of measure zero. So by \eqref{eq:DW},
\begin{equation}\label{eq:M}
M:=\#I_k=\frac{\frac\pi3+O(\delta)}{2A^2k^{-1}}=\frac{\pi k}{6A^2}+O\left(A^{-1}k^{\frac12}\right).
\end{equation}
\begin{rmk}
To construct equidistributed forms as in Theorem \ref{thm:equid}, we choose the points $z_{j,l}$ to be equidistributed on the entire domain $\Fc$. The rows begin at the height $\frac{\sqrt3}{2}$, so that the points approach the elliptic points, and end at a height $\asymp k^{\frac12}/\sqrt{\log k}$, so that the points approach the cusp as $k\to\infty$. Since the rectangles in each row tile the whole strip $\{|x|\le\frac12\}$, no points are removed near the vertical sides of $\Fc$. We only remove the rectangles that meet $\{z\in\Fc:|z|<e^\delta\}$, which lies within hyperbolic distance $O(\delta)$ of the arc in $\partial\Fc$.
\end{rmk}

For notational simplicity, we omit the subscript and superscript $k$ in the following discussion. Relabel the points $\{z_{j,l}\}_{(j,l)\in I_k}$ as $\{z_m\}_{m=1}^M$ and the rectangles as $\{\Rc_m\}_{m=1}^M$. We now show that the points are equidistributed on $\Fc$ at the rate $O(k^{-\frac12}\sqrt{\log k})$.

\begin{lemma}\label{lemma:equidpt}
Let $h\in C_0^\infty(\Fc)$. Then
\[\frac{1}{M}\sum_{1\le m\le M}h\left(z_m\right)=\frac{1}{\mu(\Fc)}\int_\Fc h(z)\,d\mu(z)+\|h\|_{C^1(\Fc)}\cdot O\left(k^{-\frac12}\sqrt{\log k}\right).\]
\end{lemma}

\begin{proof}
By \eqref{eq:Rarea2},
\[\mu\left(\Rc_m\right)=\frac1M\mu\left(\bigcup_{1\le n\le M}\Rc_n\right)\quad\text{for }m=1,\dots,M.\]
So
\begin{align*}
\frac1M\sum_{1\le m\le M}h\left(z_m\right)&=\frac{1}{\mu\left(\cup_{1\le n\le M}\Rc_n\right)}\sum_{1\le m\le M}\int_{\Rc_m}h\left(z_m\right)d\mu(z)\\
&=\frac{1}{\mu\left(\cup_{1\le n\le M}\Rc_n\right)}\int_{\cup_{1\le n\le M}\Rc_n}h(z)\,d\mu(z)\\
&\quad+\frac{1}{\mu\left(\cup_{1\le n\le M}\Rc_n\right)}\sum_{1\le m\le M}\int_{\Rc_m}\left(h\left(z_m\right)-h(z)\right)d\mu(z).
\end{align*}
Since the hyperbolic diameter of each $\Rc_m$ is at most $5Ak^{-\frac12}$, \eqref{eq:Lip} bounds the last term by
\[5Ak^{-\frac12}\|y\nabla h\|_{L^\infty(\Fc)}=\|h\|_{C^1(\Fc)}\cdot O\left(k^{-\frac12}\sqrt{\log k}\right).\]
Moreover, notice that
\[\left|\int_{\cup_{1\le n\le M}\Rc_n}h\,d\mu\right|\le\|h\|_{L^\infty(\Fc)}\mu\left(\bigcup_{1\le n\le M}\Rc_n\right).\]
Hence, \eqref{eq:DW} gives
\begin{align*}
&\quad\left|\frac{1}{\mu\left(\cup_{1\le n\le M}\Rc_n\right)}\int_{\cup_{1\le n\le M}\Rc_n}h\,d\mu-\frac{1}{\mu(\Fc)}\int_\Fc h\,d\mu\right|\\
&\le\frac{2\|h\|_{L^\infty(\Fc)}}{\mu(\Fc)}\cdot\mu\left(\Fc\setminus\bigcup_{1\le n\le M}\Rc_n\right)\\
&=\|h\|_{L^\infty(\Fc)}\cdot O\left(k^{-\frac12}\sqrt{\log k}\right).
\end{align*}
Combining the displayed estimates completes the proof.
\end{proof}
\subsection{Distribution of the peak forms}
The points $\{z_m\}_{m=1}^M$ are separated on the modular surface. Since $|z_m|\ge e^\delta$ and $\delta\ge4Ak^{-\frac12}$ by \eqref{eq:AY}, (ii) of Lemma \ref{lemma:sep} and \eqref{eq:sep} give that if $n\ne m$, then
\begin{equation}\label{eq:zd}
d_\Gamma\left(z_n,z_m\right)\ge\min\left\{\delta,\left(1-Ak^{-\frac12}\right)Ak^{-\frac12}\right\}=\left(1-Ak^{-\frac12}\right)Ak^{-\frac12}.
\end{equation}
For $m=1,\dots,M$, set
\[\Phi_m(w)=\frac{\Pi_k\left(w,z_m\right)}{\sqrt{\Pi_k\left(z_m,z_m\right)}}\quad\text{for }w\in\Fc.\]
As in Section \ref{sec:peak}, $\|\Phi_m\|_{L^2(\Fc)}=1$ for $m=1,\dots,M$. We show that the probability measures $\left|\Phi_m(w)\right|^2\,d\mu(w)$ concentrate at $z_m$. That is, for each $h\in C_0^\infty(\Fc)$,
\[\int_\Fc h(w)\left|\Phi_m(w)\right|^2\,d\mu(w)-h\left(z_m\right)\to0\quad\text{uniformly in }m\text{ as }k\to\infty.\]
This follows from the next proposition, which also provides a rate of convergence.

\begin{prop}\label{prop:Phi}
The following holds.
\begin{enumerate}[(i)]
\item Let $h\in C_0^\infty(\Fc)$. For $m=1,\dots,M$,
\[\int_\Fc h(w)\left|\Phi_m(w)\right|^2\,d\mu(w)=h\left(z_m\right)+\|h\|_{C^1(\Fc)}\cdot O\left(k^{-\frac12}\sqrt{\log k}\right).\]
\item Let $h\in L^\infty(\Fc)$. If $n\ne m$, then
\[\int_\Fc\left|h(w)\Phi_m(w)\Phi_n(w)\right|\,d\mu(w)=\|h\|_{L^\infty(\Fc)}\cdot O\left(k^{-\frac{a^2}{81}+\frac32}\right).\]
\item Define $F:\C^M\to L^2(\Fc)$ by
\[F(p)=\sum_{1\le m\le M}p_m\Phi_m\quad\text{for }p=\left(p_1,\dots,p_M\right)\in\C^M.\]
Then
\[\|F\|_{\ell_M^\infty\to L^\infty(\Fc)}=O\left(k^\frac12\right).\]
\end{enumerate}
\end{prop}

\begin{proof}
By \eqref{eq:GD}, $z_m\in\Fc_\delta$ and $\Imr z_m\le Y$. So Proposition \ref{prop:on} gives
\begin{align}
\Pi_k\left(z_m,z_m\right)&=\frac{k-1}{4\pi}+k\cdot O\left[\exp\left(-c_0k\delta^2\right)+Y\cdot \exp\left(-\frac{k}{17Y^2}\right)\right]\nonumber\\
&=\frac{k-1}{4\pi}+k\cdot O\left[k^{-c_0b^2}+k^{-\frac{b^2}{17}+\frac12}\right]\nonumber\\
&=\frac{k-1}{4\pi}+O\left[k^{-c_0b^2+1}+k^{-\frac{b^2}{17}+\frac32}\right]\nonumber\\
&=\frac{k-1}{4\pi}+O(1).\label{eq:Phiz}
\end{align}
Here, we choose $b\ge4a$, with $a$ as in \eqref{eq:a}, which also satisfies that
\begin{equation}\label{eq:b}
c_0b^2-1>0\quad\text{and}\quad\frac{b^2}{17}-\frac32>0.
\end{equation}
Set
\begin{equation}\label{eq:d}
d=\frac{ak^{-\frac12}\sqrt{\log k}}{3}.
\end{equation}
By \eqref{eq:zd}, $d_\Gamma(z_n,z_m)>2d$ if $n\ne m$. By Proposition \ref{prop:off} with $d_0=d\le1$, since $\Imr z_m\le Y\le k^{\frac12}$, if $d_\Gamma(w,z_m)\ge d$, then
\begin{equation}\label{eq:Phiw}
\left|\Pi_k\left(w,z_m\right)\right|\le C_0 k^{\frac12}\cdot ke^{-\frac{kd^2}{9}}=O\left(k^{-\frac{a^2}{81}+\frac32}\right).
\end{equation}
Hence, by \eqref{eq:Phiz}, if $d_\Gamma(w,z_m)\ge d$, then
\[\left|\Phi_m(w)\right|=\frac{\left|\Pi_k\left(w,z_m\right)\right|}{\sqrt{\Pi_k\left(z_m,z_m\right)}}=O\left(k^{-\frac{a^2}{81}+1}\right).\]
Therefore,
\begin{equation}\label{eq:Phi1}
\int_{\{w\in\Fc:d_\Gamma\left(w,z_m\right)\ge d\}}\left|\Phi_m(w)\right|\,d\mu(w)=O\left(k^{-\frac{a^2}{81}+1}\right),
\end{equation}
and
\[\int_{\{w\in\Fc:d_\Gamma\left(w,z_m\right)\ge d\}}\left|\Phi_m(w)\right|^2\,d\mu(w)=O\left(k^{-\frac{2a^2}{81}+2}\right).\]
As a result,
\begin{align*}
\int_{\left\{w\in\Fc:d_\Gamma\left(w,z_m\right)<d\right\}}\left|\Phi_m(w)\right|^2\,d\mu(w)&=\|\Phi_m\|^2_{L^2(\Fc)}-\int_{\left\{w\in\Fc:d_\Gamma\left(w,z_m\right)\ge d\right\}}\left|\Phi_m(w)\right|^2\,d\mu(w)\\
&=1+O\left(k^{-\frac{2a^2}{81}+2}\right).
\end{align*}
We also need the bound
\begin{equation}\label{eq:Phisup}
\left\|\Phi_m\right\|_{L^\infty(\Fc)}=O\left(k^\frac12\right).
\end{equation}
If $d_\Gamma(w,z_m)\ge d$, this follows from the bound above. Suppose that $d_\Gamma(w,z_m)<d$. By the Cauchy--Schwarz inequality,
\[\left|\Pi_k\left(w,z_m\right)\right|^2\le\Pi_k(w,w)\Pi_k\left(z_m,z_m\right),\]
so $|\Phi_m(w)|^2\le\Pi_k(w,w)$. Since each $|F_j|$ is $\Gamma$-invariant, so is $\Pi_k(w,w)$. Choose $\gamma\in\Gamma$ with $d_\Hb(\gamma w,z_m)<d$.

Let $n$ be an integer nearest to $\Rer\gamma w$, and set $w'=\gamma w-n$. Since
\[\left|z_m-n\right|\ge\left|z_m\right|\ge e^\delta,\]
\eqref{eq:log} gives
\[|w'|=|\gamma w-n|\ge e^{-d}\left|z_m-n\right|\ge e^{\delta-d}\ge e^{\frac\delta2}.\]
So $w'\in\Fc$, and as in \eqref{eq:GD}, $w'\in\Fc_{\frac\delta2}$. Moreover,
\[\Imr w'=\Imr\gamma w\le e^d\Imr z_m\le2Y.\]
Since $b\ge4a$ and $a\ge9\sqrt{10}$ by \eqref{eq:a}, we have $b^2\ge34$. So Proposition \ref{prop:on} with $\frac\delta2$ in place of $\delta$ gives
\[\Pi_k(w,w)=\Pi_k\left(w',w'\right)=\frac{k-1}{4\pi}+k\cdot O\left(1+k^{\frac12-\frac{b^2}{68}}\right)=O(k).\]
This proves \eqref{eq:Phisup}.

\noindent\textit{(i).} We compute that
\begin{align*}
\left|\int_{\{w\in\Fc:d_\Gamma\left(w,z_m\right)\ge d\}}h(w)\left|\Phi_m(w)\right|^2\,d\mu(w)\right|
&\le\|h\|_{L^\infty(\Fc)}\int_{\left\{w\in\Fc:d_\Gamma\left(w,z_m\right)\ge d\right\}}\left|\Phi_m(w)\right|^2\,d\mu(w)\\
&=\|h\|_{L^\infty(\Fc)}\cdot O\left(k^{-\frac{2a^2}{81}+2}\right).
\end{align*}
Moreover, by \eqref{eq:Lip},
\begin{align*}
&\quad\left|\int_{\left\{w\in\Fc:d_\Gamma(w,z_m)<d\right\}}h(z_m)\left|\Phi_m(w)\right|^2\,d\mu(w)
-\int_{\left\{w\in\Fc:d_\Gamma(w,z_m)<d\right\}}h(w)\left|\Phi_m(w)\right|^2\,d\mu(w)\right|\\
&\le\int_{\left\{w\in\Fc:d_\Gamma(w,z_m)<d\right\}}|h(z_m)-h(w)|\left|\Phi_m(w)\right|^2\,d\mu(w)\\
&\le d\|y\nabla h\|_{L^\infty(\Fc)}\int_{\left\{w\in\Fc:d_\Gamma(w,z_m)<d\right\}}\left|\Phi_m(w)\right|^2\,d\mu(w)\\
&=\|h\|_{C^1(\Fc)}\cdot O\left(k^{-\frac12}\sqrt{\log k}\right).
\end{align*}
Therefore,
\begin{align*}
&\quad\int_\Fc h(w)\left|\Phi_m(w)\right|^2\,d\mu(w)\\
&=\int_{\left\{w\in\Fc:d_\Gamma\left(w,z_m\right)<d\right\}}h(w)\left|\Phi_m(w)\right|^2\,d\mu(w) +\int_{\{w\in\Fc:d_\Gamma\left(w,z_m\right)\ge d\}}h(w)\left|\Phi_m(w)\right|^2\,d\mu(w)\\
&=h(z_m)\int_{\left\{w\in\Fc:d_\Gamma\left(w,z_m\right)<d\right\}}\left|\Phi_m(w)\right|^2\,d\mu(w)\\
&\quad+\|h\|_{C^1(\Fc)}\cdot O\left(k^{-\frac12}\sqrt{\log k}\right)+\|h\|_{L^\infty(\Fc)}\cdot O\left(k^{-\frac{2a^2}{81}+2}\right)\\
&=h(z_m)+\|h\|_{C^1(\Fc)}\cdot O\left(k^{-\frac12}\sqrt{\log k}\right).
\end{align*}
Here, $a$ is chosen as in \eqref{eq:a} so that $-\frac{2a^2}{81}+2\le-\frac12$. This proves (i).

\noindent\textit{(ii).} Since $d_\Gamma(z_n,z_m)>2d$,
\[\left\{w\in\Fc:d_\Gamma\left(w,z_n\right)<d\right\}\cap\left\{w\in\Fc:d_\Gamma\left(w,z_m\right)<d\right\}=\emptyset.\]
So if $d_\Gamma(w,z_m)<d$, then $d_\Gamma(w,z_n)\ge d$. Hence, by \eqref{eq:Phi1} and \eqref{eq:Phisup},
\begin{align*}
&\quad\int_\Fc\left|h(w)\Phi_m(w)\Phi_n(w)\right|\,d\mu(w)\\
&\le\|h\|_{L^\infty(\Fc)}\int_{\left\{w\in\Fc:d_\Gamma\left(w,z_m\right)<d\right\}}\left|\Phi_m(w)\Phi_n(w)\right|\,d\mu(w)\\
&\quad+\|h\|_{L^\infty(\Fc)}\int_{\left\{w\in\Fc:d_\Gamma\left(w,z_m\right)\ge d\right\}}\left|\Phi_m(w)\Phi_n(w)\right|\,d\mu(w)\\
&\le\|h\|_{L^\infty(\Fc)}\left\|\Phi_m\right\|_{L^\infty(\Fc)}
\int_{\left\{w\in\Fc:d_\Gamma\left(w,z_n\right)\ge d\right\}}\left|\Phi_n(w)\right|\,d\mu(w)\\
&\quad+\|h\|_{L^\infty(\Fc)}\left\|\Phi_n\right\|_{L^\infty(\Fc)}
\int_{\left\{w\in\Fc:d_\Gamma\left(w,z_m\right)\ge d\right\}}\left|\Phi_m(w)\right|\,d\mu(w)\\
&=\|h\|_{L^\infty(\Fc)}\cdot O\left(k^{\frac12}\right)\cdot O\left(k^{-\frac{a^2}{81}+1}\right)\\
&=\|h\|_{L^\infty(\Fc)}\cdot O\left(k^{-\frac{a^2}{81}+\frac32}\right).
\end{align*}
This proves (ii).

\noindent\textit{(iii).} The proof is similar to that of Lemma \ref{lemma:F}. Let $p\in\ell_M^\infty$ with $\|p\|_{\ell_M^\infty}=1$. Write
\[\Phi=\sum_{1\le m\le M}p_m\Phi_m.\]
By \eqref{eq:zd} and \eqref{eq:d}, for each $w\in\Fc$ there is at most one $m_0$ such that $d_\Gamma(w,z_{m_0})<d$. We bound the first term by \eqref{eq:Phisup}, and the other terms by \eqref{eq:Phiw} and \eqref{eq:Phiz}. Therefore, by \eqref{eq:M},
\[|\Phi(w)|\le\left|\Phi_{m_0}(w)\right|+\sum_{1\le m\le M,m\ne m_0}\left|\Phi_m(w)\right|=O\left(k^{\frac12}\right)+M\cdot O\left(k^{-\frac{a^2}{81}+1}\right)=O\left(k^{\frac12}\right).\]
Here, the first term is absent if there is no such $m_0$, and $a$ is chosen as in \eqref{eq:a} so that $-\frac{a^2}{81}+2\le\frac12$. This proves (iii).
\end{proof}

As a direct consequence of (ii) of Proposition \ref{prop:Phi} with $h=1$ and \eqref{eq:M},
\[\sum_{1\le n\le M,n\ne m}\left|\left\langle\Phi_m,\Phi_n\right\rangle_{L^2(\Fc)}\right|
\le M\cdot O\left(k^{-\frac{a^2}{81}+\frac32}\right)
=O\left(k^{-\frac{a^2}{81}+\frac52}\right).\]
We next follow the strategy in Section \ref{sec:ortho} to construct an orthonormal set $\{\Psi_m\}_{m=1}^M$. Define the Gram matrix
\[\Delta=\left(\left\langle\Phi_m,\Phi_j\right\rangle_{L^2(\Fc)}\right)_{m,j=1}^M.\]
Then $\Delta_{mm}=\|\Phi_m\|_{L^2(\Fc)}^2=1$, and
\[\eta:=\sup_{1\le m\le M}\sum_{1\le j\le M,j\ne m}\left|\Delta_{mj}\right|=O\left(k^{-\frac{a^2}{81}+\frac52}\right).\]
So $\Delta$ is strictly diagonally dominant. Denote by $W$ the matrix $\Delta^{-\frac12}$. Then $W=\Id+H$, where $H$ is an $M\times M$ matrix satisfying
\begin{equation}\label{eq:H}
\|H\|_{\ell_M^\infty\to\ell_M^\infty}=O(\eta)=O\left(k^{-\frac{a^2}{81}+\frac52}\right);
\end{equation}
see Han \cite[Equation 3.5]{Ha1}. That is, $W_{mm}=1+O(\eta)$ and
\[\sup_{1\le m\le M}\sum_{1\le j\le M,j\ne m}\left|W_{mj}\right|=O(\eta).\]
Since $W$ is Hermitian, the same bound holds for the sums over columns:
\[\sup_{1\le j\le M}\sum_{1\le l\le M,l\ne j}\left|W_{lj}\right|=O(\eta).\]
For $m=1,\dots,M$, define
\[\Psi_m=\sum_{1\le j\le M}W_{mj}\Phi_j.\]
Then $\{\Psi_m\}_{m=1}^M$ is an orthonormal set, which is a small perturbation of $\{\Phi_m\}_{m=1}^{M}$. In particular, we have the following.

\begin{cor}\label{cor:Psi}
The following holds.
\begin{enumerate}[(i)]
\item Let $h\in C_0^\infty(\Fc)$. For $m=1,\dots,M$,
\[\int_\Fc h(w)\left|\Psi_m(w)\right|^2\,d\mu(w)=h\left(z_m\right)+\|h\|_{C^1(\Fc)}\cdot O\left(k^{-\frac12}\sqrt{\log k}\right).\]
\item Let $h\in L^\infty(\Fc)$. If $n\ne m$, then
\[\int_\Fc\left|h(w)\Psi_m(w)\Psi_n(w)\right|\,d\mu(w)=\|h\|_{L^\infty(\Fc)}\cdot O\left(k^{-\frac{a^2}{81}+\frac52}\right).\]
\end{enumerate}
\end{cor}

\begin{proof}
\textit{(i).} We compute that
\begin{align*}
\int_\Fc h(w)\left|\Psi_m(w)\right|^2\,d\mu(w)
&=\sum_{1\le j,l\le M}W_{mj}\ol{W_{ml}}\int_\Fc h(w)\Phi_j(w)\ol{\Phi_l(w)}\,d\mu(w)\\
&=\left|W_{mm}\right|^2\int_\Fc h(w)\left|\Phi_m(w)\right|^2\,d\mu(w)\\
&\quad+\sum_{1\le j\le M,j\ne m}\left|W_{mj}\right|^2\int_\Fc h(w)\left|\Phi_j(w)\right|^2\,d\mu(w)\\
&\quad+\sum_{1\le j,l\le M,j\ne l}W_{mj}\ol{W_{ml}}\int_\Fc h(w)\Phi_j(w)\ol{\Phi_l(w)}\,d\mu(w).
\end{align*}
By (i) of Proposition \ref{prop:Phi} and \eqref{eq:H}, the first term is
\[\left[1+O(\eta)\right]\left[h\left(z_m\right)+\|h\|_{C^1(\Fc)}\cdot O\left(k^{-\frac12}\sqrt{\log k}\right)\right]=h\left(z_m\right)+\|h\|_{C^1(\Fc)}\cdot O\left(k^{-\frac12}\sqrt{\log k}\right).\]
The second term is bounded by
\[\|h\|_{L^\infty(\Fc)}\left(\sum_{1\le j\le M,j\ne m}\left|W_{mj}\right|\right)^2=\|h\|_{L^\infty(\Fc)}\cdot O\left(\eta^2\right).\]
By (ii) of Proposition \ref{prop:Phi}, the third term is bounded by
\[\left(\sum_{1\le j\le M}\left|W_{mj}\right|\right)^2\max_{j\ne l}\int_\Fc\left|h(w)\Phi_j(w)\Phi_l(w)\right|\,d\mu(w)=\|h\|_{L^\infty(\Fc)}\cdot O\left(k^{-\frac{a^2}{81}+\frac32}\right),\]
since $\sum_{1\le j\le M}|W_{mj}|=1+O(\eta)$. Here, $a$ is chosen as in \eqref{eq:a} so that $-\frac{a^2}{81}+\frac52\le-\frac12$, so that $\eta=O(k^{-\frac12})$. This proves (i).

\textit{(ii).} We compute that
\begin{align*}
\int_\Fc\left|h(w)\Psi_m(w)\Psi_n(w)\right|\,d\mu(w)
&\le\sum_{1\le j\le M}\left|W_{mj}W_{nj}\right|\int_\Fc|h(w)|\left|\Phi_j(w)\right|^2\,d\mu(w)\\
&\quad+\sum_{1\le j,l\le M,j\ne l}\left|W_{mj}W_{nl}\right|\int_\Fc\left|h(w)\Phi_j(w)\Phi_l(w)\right|\,d\mu(w).
\end{align*}
Since $n\ne m$, $W_{nm}$ is off the diagonal of the matrix $W$, so $|W_{nm}|=O(\eta)$. Hence,
\[\sum_{1\le j\le M}\left|W_{mj}W_{nj}\right|\le\left|W_{mm}\right|\left|W_{nm}\right|+\max_{1\le j\le M}\left|W_{nj}\right|\sum_{1\le j\le M,j\ne m}\left|W_{mj}\right|=O(\eta).\]
So the first sum is $\|h\|_{L^\infty(\Fc)}\cdot O(\eta)$. By (ii) of Proposition \ref{prop:Phi}, the second sum is bounded by
\[\left(\sum_{1\le j\le M}\left|W_{mj}\right|\right)\left(\sum_{1\le l\le M}\left|W_{nl}\right|\right)\max_{j\ne l}\int_\Fc\left|h(w)\Phi_j(w)\Phi_l(w)\right|\,d\mu(w)=\|h\|_{L^\infty(\Fc)}\cdot O\left(k^{-\frac{a^2}{81}+\frac32}\right).\]
This proves (ii).
\end{proof}

\subsection{Equidistribution of forms}
Define
\[U_m=\frac{1}{\sqrt M}\sum_{1\le l\le M}e^{\frac{2\pi iml}{M}}\Psi_l.\]
In this subsection, we choose $a$ in the parameter $A=a\sqrt{\log k}$ so that $\{u_m\}_{m=1}^M$ satisfies the conditions in Theorem \ref{thm:equid}. Here, as in Section \ref{sec:ortho}, $u_m(z)=y^{-\frac k2}U_m(z)$ for $m=1,\dots,M$. Since $\{\Psi_l\}_{l=1}^M$ is orthonormal, so is $\{U_m\}_{m=1}^M$. By \eqref{eq:M}, $M\asymp\frac{k}{\log k}$, which proves (i) of Theorem \ref{thm:equid}.

We show that $U_m$ is equidistributed at the rate $O(k^{-\frac12}\sqrt{\log k})$. Let $h\in C_0^\infty(\Fc)$. Then
\begin{align*}
\int_\Fc h(w)\left|U_m(w)\right|^2\,d\mu(w)
&=\frac1M\sum_{1\le j,l\le M}e^{\frac{2\pi im(j-l)}{M}}\left\langle h\Psi_j,\Psi_l\right\rangle_{L^2(\Fc)}\\
&=\frac1M\sum_{1\le j\le M}\left\langle h\Psi_j,\Psi_j\right\rangle_{L^2(\Fc)}+
\frac1M\sum_{1\le j,l\le M,j\ne l}e^{\frac{2\pi im(j-l)}{M}}\left\langle h\Psi_j,\Psi_l\right\rangle_{L^2(\Fc)}.
\end{align*}
By (i) of Corollary \ref{cor:Psi} and Lemma \ref{lemma:equidpt},
\begin{align*}
\frac1M\sum_{1\le j\le M}\left\langle h\Psi_j,\Psi_j\right\rangle_{L^2(\Fc)}
&=\frac1M\sum_{1\le j\le M}h\left(z_j\right)+\|h\|_{C^1(\Fc)}\cdot O\left(k^{-\frac12}\sqrt{\log k}\right)\\
&=\frac3\pi\int_\Fc h(z)\,d\mu(z)+\|h\|_{C^1(\Fc)}\cdot O\left(k^{-\frac12}\sqrt{\log k}\right).
\end{align*}
By (ii) of Corollary \ref{cor:Psi} and \eqref{eq:M},
\begin{align*}
\left|\frac1M\sum_{1\le j,l\le M,j\ne l}e^{\frac{2\pi im(j-l)}{M}}\left\langle h\Psi_j,\Psi_l\right\rangle_{L^2(\Fc)}\right|
&\le M\cdot\|h\|_{L^\infty(\Fc)}\cdot O\left(k^{-\frac{a^2}{81}+\frac52}\right)\\
&=\|h\|_{L^\infty(\Fc)}\cdot O\left(k^{-\frac{a^2}{81}+\frac72}\right)\\
&=\|h\|_{L^\infty(\Fc)}\cdot O\left(k^{-\frac12}\right),
\end{align*}
provided that $-\frac{a^2}{81}+\frac72\le-\frac12$. All conditions on $a$ in this section, namely
\[-\frac{2a^2}{81}+2\le-\frac12,\quad-\frac{a^2}{81}+2\le\frac12,\quad-\frac{a^2}{81}+\frac52\le-\frac12,\quad\text{and}\quad-\frac{a^2}{81}+\frac72\le-\frac12,\]
hold if
\begin{equation}\label{eq:a}
a\ge9\sqrt{10}.
\end{equation}
We then choose $b$ such that $b\ge4a$ and \eqref{eq:b} holds. Under these conditions, (ii) of Theorem \ref{thm:equid} holds.

Finally, we establish the upper and lower bounds of the sup norm of $U_m$. Using (iii) of Proposition \ref{prop:Phi}, \eqref{eq:M}, and \eqref{eq:H}, and proceeding as in Section \ref{sec:ortho},
\begin{align*}
\left\|U_m\right\|_{L^\infty(\Fc)}&=\left\|\frac{1}{\sqrt M}\sum_{1\le l\le M}e^{\frac{2\pi iml}{M}}\Psi_l\right\|_{L^\infty(\Fc)}\\
&=\left\|\frac{1}{\sqrt M}\sum_{1\le j\le M}\left(\sum_{1\le l\le M}W_{lj}e^{\frac{2\pi iml}{M}}\right)\Phi_j\right\|_{L^\infty(\Fc)}\\
&\le\frac{1}{\sqrt M}\|F\|_{\ell^\infty_M\to L^\infty(\Fc)}\cdot\|W^\tr\|_{\ell_M^\infty\to\ell_M^\infty}\\
&=O\left(\frac{\sqrt{\log k}}{k^\frac12}\right)\cdot O\left(k^\frac12\right)\cdot\left[1+O\left(k^{-\frac{a^2}{81}+\frac52}\right)\right]\\
&=O\left(\sqrt{\log k}\right).
\end{align*}
For the lower bound of $\|U_m\|_{L^\infty(\Fc)}$, by \eqref{eq:Phiz},
\[\Phi_m\left(z_m\right)=\sqrt{\Pi_k\left(z_m,z_m\right)}=\sqrt{\frac{k-1}{4\pi}+O(1)}=\sqrt{\frac{k}{4\pi}}+O\left(k^{-\frac12}\right).\]
If $j\ne m$, then $d_\Gamma(z_m,z_j)>2d$ by \eqref{eq:zd}, so
\[\Phi_j\left(z_m\right)=O\left(k^{-\frac{a^2}{81}+1}\right).\]
By \eqref{eq:H},
\begin{align*}
\Psi_m\left(z_m\right)&=W_{mm}\Phi_m\left(z_m\right)+\sum_{1\le j\le M,j\ne m}W_{mj}\Phi_j\left(z_m\right)\\
&=\left[1+O(\eta)\right]\cdot\left[\sqrt{\frac{k}{4\pi}}+O\left(k^{-\frac12}\right)\right]+O(\eta)\cdot O\left(k^{-\frac{a^2}{81}+1}\right)\\
&=\sqrt{\frac{k}{4\pi}}+O(1),
\end{align*}
since $\eta k^{\frac12}=O(1)$ by \eqref{eq:a}. Moreover, since the sums of $|W_{lj}|$ over $l\ne j$ are $O(\eta)$,
\begin{align*}
\sum_{1\le l\le M,l\ne m}\left|\Psi_l\left(z_m\right)\right|
&\le\left|\Phi_m\left(z_m\right)\right|\sum_{1\le l\le M,l\ne m}\left|W_{lm}\right|+\sum_{1\le j\le M,j\ne m}\left|\Phi_j\left(z_m\right)\right|\sum_{1\le l\le M}\left|W_{lj}\right|\\
&=O\left(k^\frac12\eta\right)+M\cdot O\left(k^{-\frac{a^2}{81}+1}\right)\\
&=O\left(k^{-\frac12}\right).
\end{align*}
Therefore, by \eqref{eq:M},
\begin{align*}
\left|U_m\left(z_m\right)\right|
&=\left|\frac{1}{\sqrt M}\sum_{1\le l\le M}e^{\frac{2\pi iml}{M}}\Psi_l\left(z_m\right)\right|\\
&\ge\frac{1}{\sqrt M}\left|\Psi_m\left(z_m\right)\right|-\frac{1}{\sqrt M}\sum_{1\le l\le M,l\ne m}\left|\Psi_l\left(z_m\right)\right|\\
&=\left[\frac{\pi k}{6a^2\log k}+O\left(\frac{k^\frac12}{\sqrt{\log k}}\right)\right]^{-\frac12}\cdot\left[\sqrt{\frac{k}{4\pi}}+O(1)\right]\\
&\gg\sqrt{\log k}.
\end{align*}
The same argument, with $z_m$ replaced by $z_j$, gives
\begin{equation}\label{eq:Uzj}
\left|U_m\left(z_j\right)\right|\gg\sqrt{\log k}\quad\text{for }j=1,\dots,M.
\end{equation}
This proves (iii) of Theorem \ref{thm:equid} and completes the proof.

\section*{Acknowledgements}
We thank Zeev Rudnick for his helpful comments on an earlier draft of this paper.

\appendix
\section{Average sup norms in an orthonormal basis of cusp forms}\label{sec:Av}

\begin{center}
  \textit{by Peter Humphries}
  \footnote{Address:Department of Mathematics, University of Virginia, Charlottesville, VA 22904, USA. 
  \\
  Email: pclhumphries@gmail.com}
\end{center}

\medskip


Recall that $\Sc_k$ is the Hilbert space of cusp forms of weight $k$ for the modular group $\Gamma=\SL_2(\Z)$. In this appendix, we prove that every orthonormal basis of $\Sc_k$ contains a cusp form whose sup norm is at least of order $k^\frac14$. Hence, no orthonormal basis of $\Sc_k$ consists entirely of uniformly bounded cusp forms, so the density one in Problem \ref{prob:Bdd} cannot be replaced by an entire basis.

\begin{thm}[Lower bound for sup norms in a basis]\label{thm:av}
Let $k\ge12$ be an even integer with $k\ne14$. Write $z=x+iy$. Let $\Bc_k$ be an orthonormal basis of $\Sc_k$. Then
\[\sum_{f\in\Bc_k}\sup_{z\in\Fc}\left|y^\frac k2f(z)\right|^2\ge\frac{1}{4\pi\sqrt{2\pi}}\cdot k^{\frac{3}{2}}+O\left(k^\frac12\right).\]
Consequently, since $\#\Bc_k=\dim\Sc_k=\frac{k}{12}+O(1)$,
\[\max_{f\in\Bc_k}\sup_{z\in\Fc}\left|y^\frac k2 f(z)\right|\ge\sqrt{\frac{3}{\pi\sqrt{2\pi}}}\cdot k^{\frac14}+O\left(k^{-\frac34}\right).\]
\end{thm}

\begin{proof}
Let $f\in\Bc_k$. Write the Fourier expansion of $f$ at the cusp as
\[f(z)=\sum_{1\le n<\infty}\rho_f(n)(4\pi n)^{\frac k2} e(nz),\]
where $e(z)=e^{2\pi iz}$ for $z\in\C$. Then the $n$-th Fourier coefficient $\rho_f(n)$ satisfies
\[\int_{-\frac12}^\frac12f(x+iy)e(-nx)\,dx=\rho_f(n)(4\pi n)^{\frac k2}e^{-2\pi ny}.\]
Since $|e(-x)|=1$,
\[\sup_{-\frac12\le x\le \frac12}|f(x+iy)|\ge \left|\int_{-\frac12}^\frac12f(x+iy)e(-x)\,dx \right|.\]
It follows that
\[\sup_{-\frac12\le x\le\frac12}\left|y^\frac k2f(x+iy)\right|^2\ge\left|y^{\frac k2}\int_{-\frac12}^\frac12f(x+iy)e(-x)\,dx\right|^2=\left|\rho_f(1)\right|^2(4\pi y)^ke^{-4\pi y}.\]
Notice that
\[\max_{y>0}(4\pi y)^ke^{-4\pi y}=k^ke^{-k},\]
which is attained at $y=\frac{k}{4\pi}$. Since $|y^\frac k2f(z)|$ is $\Gamma$-invariant, its supremum over $\Fc$ equals its supremum over $\Hb$. Hence,
\begin{equation}\label{eq:sup1}
\sup_{z\in\Fc}\left|y^\frac k2f(z)\right|^2\ge\left|\rho_f(1)\right|^2k^ke^{-k}.
\end{equation}
The Petersson trace formula (see Iwaniec \cite[Theorem 3.6]{I1}) states that for integers $m,n\ge1$,
\[\sqrt{mn}\sum_{f\in\Bc_k}\overline{\rho_f(m)}\rho_f(n)=\frac{\delta_{mn}}{4\pi(k-2)!}+\frac{i^{-k}}{2(k-2)!}\sum_{1\le c<\infty}\frac{S(m,n;c)}{c}J_{k - 1}\left(\frac{4\pi\sqrt{mn}}{c}\right),\]
where $\delta_{mn}$ is the Kronecker delta, $J_{k-1}$ is the Bessel function of the first kind of order $k-1$, and $S(m,n;c)$ is the Kloosterman sum
\[S(m,n;c)=\sum_{\substack{a,d\in\Z/c\Z\\ad=1\pmod c}}e\left(\frac{ma+nd}{c}\right).\]
Setting $m=n=1$ in the Petersson trace formula and applying \eqref{eq:sup1}, we obtain
\begin{equation}\label{eq:supsum}
\sum_{f\in\Bc_k}\sup_{z\in\Fc}\left|y^\frac k2f(z)\right|^2\ge\frac{k^ke^{-k}}{4\pi(k-2)!}+\frac{k^ke^{-k}}{2i^k(k-2)!}\sum_{1\le c<\infty}\frac{S(1,1;c)}{c}J_{k-1}\left(\frac{4\pi}{c}\right).
\end{equation}
The first term in \eqref{eq:supsum} is estimated using Stirling's formula:
\begin{align*}
\frac{k^ke^{-k}}{4\pi(k-2)!}&=\frac{k^ke^{-k}\cdot k(k-1)}{4\pi k!}\\
&=\frac{k^ke^{-k}\cdot k(k-1)}{4\pi\cdot\sqrt{2\pi}k^{k+\frac12}e^{-k}\left[1+O\left(k^{-1}\right)\right]}\\
&=\frac{1}{4\pi\sqrt{2\pi}}\cdot k^\frac32+O\left(k^\frac12\right).
\end{align*}
We now show that the second term in \eqref{eq:supsum} tends to $0$ as $k\to\infty$, which completes the proof. We use the trivial bound
\[|S(1,1;c)|\le c.\]
By Abramowitz--Stegun \cite[Equation 9.1.62]{AS},
\[\left|J_{k-1}(t)\right|\le\frac{1}{(k-1)!}\left(\frac t2\right)^{k-1}\quad\text{for }t>0.\]
Notice that
\[(k-1)!\ge\left(\frac{k-1}{e}\right)^{k-1}\quad\text{and}\quad\frac{k^ke^{-k}}{(k-2)!}\ll k^\frac32,\]
where the second bound follows from the estimate above. So the second term in \eqref{eq:supsum} is bounded by
\[\frac{k^ke^{-k}(2\pi)^{k-1}}{2(k-2)!(k-1)!}\sum_{1\le c<\infty}\frac{1}{c^{k-1}}\ll k^\frac32\left(\frac{2\pi e}{k-1}\right)^{k-1}\zeta(k-1),\]
which tends to $0$ as $k\to\infty$.
\end{proof}

\begin{rmk}
In fact, we have shown that every orthonormal basis $\Bc_k$ contains a cusp form whose sup norm on the line $\{\Imr z=\frac{k}{4\pi}\}$ is at least of order $k^\frac14$:
\[\max_{f\in\Bc_k}\sup_{-\frac12\le x\le\frac12}\left|\left(\frac{k}{4\pi}\right)^\frac k2 f\left(x+\frac{ik}{4\pi}\right)\right|\gg k^\frac14.\]
This is consistent with the random model of Huang--Lester--Wigman--Yesha \cite{HLWY}, where the global supremum of random cusp forms is attained in the cusp.
\end{rmk}


\end{document}